\documentclass[10pt,a4paper,reqno]{amsart}
\usepackage{amsmath,amssymb,amsthm}
\usepackage[hmargin=32mm,vmargin=27mm,marginparwidth=25mm,marginparsep=3mm]{geometry}
\usepackage{indentfirst}
\usepackage{microtype}
\usepackage[backgroundcolor=orange!25,linecolor=orange,textsize=footnotesize]{todonotes}
\usepackage{tikz}
\usepackage[hidelinks]{hyperref}
\numberwithin{equation}{section}

\theoremstyle{plain}
\newtheorem{theorem}{Theorem}[section]
\newtheorem{lemma}{Lemma}[section]
\newtheorem{proposition}{Proposition}[section]
\newtheorem{conjecture}{Conjecture}[section]
\newtheorem{corollary}{Corollary}[section]

\theoremstyle{remark}
\newtheorem{remark}{Remark}[section]

\newcommand{\Z}{\mathbb Z}
\newcommand{\Q}{\mathbb Q}
\newcommand{\R}{\mathbb R}
\newcommand{\C}{\mathbb C}
\DeclareMathOperator{\Var}{Var}

\title[Lattice points on strictly convex graphs]
 {Lattice points on strictly convex $C^4$ graphs}

\author{Mingfeng Chen}
\address{Institut des Hautes \'Etudes Scientifiques, 91440 Bures-sur-Yvette, France}
\email{chenmf@ihes.fr}

\author{Yakun Xi}
\address{School of Mathematical Sciences, Zhejiang University, Hangzhou, Zhejiang, China}
\email{yakunxi@zju.edu.cn}

\author{Xuerui Yang}
\address{School of Mathematical Sciences, Zhejiang University, Hangzhou, Zhejiang, China}
\email{xueruiy3@zju.edu.cn}


\date{\today}

\begin{document}

\begin{abstract}
We show that the $N$-fold dilation of a normalized strictly convex $C^4$ graph on $[0,1]$ contains $O_\varepsilon(N^{\frac{1}{2}+\varepsilon})$ lattice points. The same bound holds for strictly convex $C^3$ graphs whose third derivative has bounded variation. This matches the exponent
in Bombieri and Pila's theorem for fixed strictly convex $C^\infty$
graphs, with a uniform constant and no positive lower bound on the
curvature. The proof combines the determinant method with a coefficient-packing argument. Under a $C^3$ bound alone, we obtain the exponent $\frac{4}{7}$, improving the classical bound of Swinnerton-Dyer. As an application, we also obtain essentially sharp $L^p$ bounds for eigenfunctions on $\mathbb T^2$ associated with strictly convex $C^4$ level curves.
\end{abstract}

\maketitle

\section{Statement and scales}\label{sec:statement}

Let $f\colon[0,1]\to\R$ be a strictly convex function, and let $N\ge2$ be a real number. We are interested in the number of lattice points on the graph of $f$ after dilation by a factor of $N$ in both coordinates. Setting $Y=F(X)=Nf(X/N)$, we denote this number by 
\[
 S_N(f)=\#\{X\in[0,N]\cap\Z:F(X)\in\Z\}.
\]
Our main result is a uniform square-root bound for strictly convex functions $f\in C^4([0,1])$.

\begin{theorem}\label{thm:main}
Let $B\ge1$ and let $f\in C^4([0,1])$ be strictly convex, meaning that between any two points of its graph, the graph lies strictly below the line segment joining them. If $\max_{0\le r\le4}\|f^{(r)}\|_\infty\le B$, then for every $\varepsilon>0$ and every real $N\ge2$,
\begin{equation}\label{eq:main}
 S_N(f)\lesssim_{B,\varepsilon}N^{\frac{1}{2}+\varepsilon}.
\end{equation}
The same bound holds for strictly convex $f\in C^3([0,1])$ with $\max_{0\le r\le3}\|f^{(r)}\|_\infty\le B$ whose third derivative satisfies the Lipschitz condition
\[
 |f'''(t)-f'''(s)|\le B|t-s|\qquad(s,t\in[0,1]).
\]
\end{theorem}

In fact, essentially the same proof yields the following stronger result.

\begin{theorem}\label{thm:bv}
Let $B\ge1$ and let $f\in C^3([0,1])$ be strictly convex. If
\[
 \max_{0\le r\le3}\|f^{(r)}\|_\infty+\Var_{[0,1]}(f''')\le B,
\]
then for every $\varepsilon>0$ and every real $N\ge2$,
\[
 S_N(f)\lesssim_{B,\varepsilon}N^{\frac{1}{2}+\varepsilon}.
\]
\end{theorem}

Swinnerton-Dyer~\cite[Theorem~3]{SD74} proved a bound with exponent $\frac{3}{5}$ for dilations of a fixed strictly convex $C^3$ curve, and Schmidt~\cite{S85} gave a uniform version under the assumption that $f'''$ does not vanish. Confirming a conjecture of Sarnak, Bombieri and Pila~\cite[Theorem~7]{BP89} obtained the exponent $\frac{1}{2}$ for each fixed strictly convex $C^\infty$ graph, with an implied constant depending on the function. Pila~\cite[Theorem~3]{P91} subsequently established the same exponent for fixed $C^{104}$ graphs under a nonvanishing condition on the conic Wronskian.

Theorem~\ref{thm:main} achieves the Bombieri--Pila exponent under a $C^4$ regularity assumption, with a uniform constant and no positive lower bound on the curvature. Theorem~\ref{thm:bv} further applies to functions such as $f(t)=t^{\frac{7}{2}}$, whose third derivative $f'''(t)=\frac{105}{8}\sqrt{t}$ is increasing and hence of bounded variation, but is not Lipschitz.

It is well known that \eqref{eq:main} fails for $f\in C^2([0,1])$. Indeed, Jarn\'ik's construction~\cite{J26} shows that the sharp exponent for $C^2$ curves is $\frac{2}{3}$ rather than $\frac{1}{2}$ (see Cairo and Zhang~\cite{CZ25} for a higher-dimensional analogue).
For strictly convex $f\in C^3([0,1])$ with $\max_{0\le r\le3}\|f^{(r)}\|_\infty\le B$, we obtain
\[
 S_N(f)\lesssim_{B,\varepsilon}N^{\frac{4}{7}+\varepsilon},
\]
improving the exponent $\frac{3}{5}$ of Swinnerton-Dyer~\cite{SD74} and Schmidt~\cite{S85}. As we shall see in Section~\ref{sec:c3-comparison}, this follows from essentially the same proof as Theorem~\ref{thm:main}, using the ordinary quadratic Taylor approximation on shorter arcs.

Schmidt~\cite{S85} conjectured that the exponent $\frac{3}{5}$ for strictly convex $C^3$ graphs with non-vanishing third derivative can be lowered to $\frac{1}{2}$ (see also~\cite{BP89} and~\cite[Section~5]{BL25}). In our normalized setting, this raises the corresponding question of whether a bounded $C^3$ norm alone suffices for the square-root exponent.

\begin{conjecture}[Uniform $C^3$ bound]
\label{conj:c3-square-root}
Let $B\ge1$ and let $f\in C^3([0,1])$ be strictly convex with $\max_{0\le r\le3}\|f^{(r)}\|_\infty\le B$. Then for every $\varepsilon>0$ and every real $N\ge2$,
\[
 S_N(f)\lesssim_{B,\varepsilon}N^{\frac{1}{2}+\varepsilon}.
\]
\end{conjecture}
\begin{remark}
    After completing this paper, we asked the newly released ChatGPT 6.3 Astra about the uniform $C^3$ bound in Conjecture \ref{conj:c3-square-root}. The model consistently proposed proofs invoking a recently announced result on Vojta's conjecture \cite{OAI26}. The proof of that result lies outside our area of expertise, and we have not independently verified the model's arguments. We record these exchanges solely for transparency. We claim neither a proof of Conjecture \ref{conj:c3-square-root} nor priority for its resolution.
\end{remark}
For $f(t)=\frac{t^2}{2}$ we have $S_{2m^2}(f)=m+1$. Hence the exponent $\frac{1}{2}$ in Theorems~\ref{thm:main} and~\ref{thm:bv} and in Conjecture~\ref{conj:c3-square-root} is sharp. On the other hand, the bound $S_N(f)=O(\sqrt N)$ can fail even for a fixed strictly convex $C^\infty$ function (see Section~\ref{sec:endpoint}).

 We record an application of Theorem~\ref{thm:main} to the $L^p$ estimates of eigenfunctions on the flat torus $\mathbb T^2=\R^2/\Z^2$. Let $P(\xi)$ be positive and homogeneous of degree one in $\R^2\setminus\{0\}$, and let $e_\lambda$ be an $L^2$-normalized eigenfunction of $P(D)$, i.e.,
\[
e_\lambda(x)=\sum_{k\in\Z^2:P(k)=\lambda}a_k e^{2\pi i k\cdot x},\qquad \sum_k|a_k|^2=1.
\]

\begin{corollary}\label{cor:torus}
Suppose that $\Sigma=\{\xi:P(\xi)=1\}$ is a strictly convex closed $C^4$ curve. Then for any $\varepsilon>0$ and $\lambda\ge2$ we have
\begin{equation}\label{eq:torus}
\|e_\lambda\|_{L^p(\mathbb T^2)}\lesssim_{P,\varepsilon}\lambda^{\sigma(p)+\varepsilon},\qquad \sigma(p)=\max\left\{0,\frac14-\frac{3}{2p}\right\},\quad 2\le p\le\infty.
\end{equation}
Up to the $\lambda^\varepsilon$ loss, \eqref{eq:torus} is sharp even if $\Sigma$ is $C^\infty$ and has everywhere nonvanishing curvature.
\end{corollary}
Indeed, the case $p=\infty$ follows from Theorem~\ref{thm:main} and Cauchy--Schwarz, so by interpolation it suffices to consider $p=6$. For this we apply Roy's decoupling theorem~\cite[Theorem~1.5]{Roy25} locally with $R=\lambda^3$. By (J1) in~\cite{Roy25}, the corresponding rectangles on $\lambda\Sigma$ have area $O_P(\lambda^{-1})$ and hence contain at most two points of $\lambda\Sigma\cap\Z^2$ for large $\lambda$, since any three such points form a triangle of area at least $1/2$ (see Section~\ref{sec:short-groups}).

Taking $\Sigma$ to agree with the parabola $\xi_2=1-\xi_1^2/2$ near $(0,1)$, we obtain sharpness for $p>6$ from the same example with $\lambda=2m^2$ (see also Demeter and Germain~\cite[Remark~4.8]{DG24}).

When $\Sigma$ is the unit circle, the divisor bound gives $\|e_\lambda\|_p\lesssim_\varepsilon\lambda^\varepsilon$ for all $p$. Thus a change on an arbitrarily short arc of the circle can already give rise to polynomial growth for every $p>6$. It is interesting to note that the critical exponent $p=6$ coincides with that in Sogge's estimates~\cite{Sogge88} on compact surfaces, although the growth rates are quite different. Indeed, for $6<p\le\infty$, $\sigma(p)$ lies strictly between $0$ and $\frac12-\frac2p$, the sharp exponents for Laplace eigenfunctions on the standard flat torus and the round sphere, respectively.

We make a few preparations before outlining the proof of Theorem~\ref{thm:main}.

\subsection{Normalization to \texorpdfstring{$B=1$}{B=1}}

By the mean value theorem, if $\|f^{(4)}\|_\infty\le B$, then $f'''$ is $B$-Lipschitz. It therefore suffices to prove Theorem~\ref{thm:main} under Lipschitz continuity. Let $b=\lceil B\rceil$, $g=f/b$ and $N'=bN$. Since
\[
 N'g\left(\frac{bX}{N'}\right)=Nf\left(\frac{X}{N}\right),
\]
each lattice point $(X,F(X))$ gives rise to a lattice point $(bX,F(X))$ on the graph of $N'g(\cdot/N')$. Thus $S_N(f)\le S_{bN}(g)$. As $g$ satisfies the hypotheses of Theorem~\ref{thm:main} with $B=1$ and $b$ depends only on $B$, we may assume henceforth that $B=1$.

Since $F^{(r)}(X)=N^{1-r}f^{(r)}(X/N)$ for $0\le r\le3$, we have
\begin{equation}\label{eq:physical}
 |F|\le N,\quad |F'|\le1,\quad 0\le F''\le N^{-1},\quad |F'''|\le N^{-2}.
\end{equation}
Similarly, substituting $F'''(X)=N^{-2}f'''(X/N)$ into the Lipschitz bound gives
\begin{equation}\label{eq:scaled-lipschitz}
 \big|F'''(X)-F'''(X')\big|\le N^{-3}|X-X'|,\quad \text{where }X,X'\in[0,N].
\end{equation}
It therefore suffices to work under \eqref{eq:physical} and \eqref{eq:scaled-lipschitz} for the rest of the proof. Throughout the paper, we use the asymptotic notation described in Section~\ref{sec:notation}.

\subsection{Curvature and span scales}
If every arc of horizontal length $\sqrt N$ contained $O(1)$ lattice points, we would immediately obtain $S_N(f)\lesssim\sqrt N$. Thus we need to understand when a short arc can contain many lattice points and how often this can happen.

To this end, we fix the number of points and allow the length of the arc to vary. Within each dyadic curvature range, we order the lattice points from left to right and divide them into disjoint blocks of a fixed size, which we call \emph{groups}. Let $\rho$ denote the scale of $f''$ on this range, so that $F''\sim\rho/N$. Fix some $0<\tau<\min(\frac{\varepsilon}{10},\frac{1}{20})$, we define the threshold scales
\begin{equation}\label{eq:global-scales}
 \kappa=N^{-\frac{1}{2}},\quad H=N^{\frac{1}{2}-\tau}.
\end{equation}
For points in a group with horizontal coordinates $X_0<\cdots<X_i$, we call $h=X_i-X_0$ the \emph{span} of the group. The points with curvature $\le \kappa$ will be handled by an elementary triangle-area argument, while points with large curvature will be dealt with by the polynomial method, which applies to groups of span $h\le H$. In particular, this choice of $H$ keeps the number of long groups near the square-root scale. Namely, since groups within a fixed curvature range have disjoint horizontal intervals, at most $N/H=N^{\frac{1}{2}+\tau}$ groups can have span greater than $H$.

\subsection{Outline of the proof}

Let us consider a short group of lattice points on the dilated graph. Subtracting the tangent line at the first point and making a suitable horizontal shear, we can eliminate the cubic term in the Taylor expansion. We are then left with a collection of points lying within a thin neighborhood of a parabola, say $v=au^2$. The key point is that in this thin neighborhood, the difference $u^2-\frac{v}{a}$ is much smaller than $u^2$. We therefore use a basis of polynomials consisting of
\[
 \Big(u^2-\frac{v}{a}\Big)^\ell u^\nu v^m,\qquad \nu=0,1,
\]
instead of the ordinary monomials $u^iv^r$ to obtain a small quantity in the determinant method of Bombieri and Pila. As a result, we get a polynomial of bounded degree that vanishes on all the points of the group.

Of course, the polynomial may be different for each group, and it is not clear at this stage how to count the groups. The main idea is to use the fact that an irreducible factor $\Phi$ of this polynomial vanishes at many lattice points to obtain bounds on the polynomial coefficients in the above basis. This is achieved by a coefficient-packing argument in Section~\ref{sec:packing}.

It turns out that these bounds, together with Minkowski's Second Theorem, force the slope of the tangent at the first point of the group to be close to a rational number with a small denominator. We are thus led to a rational point counting problem.

\subsection{Organization of the paper}
After the reduction to short groups in Section~\ref{sec:short-groups}, the next three sections are devoted to the proof of Lemma~\ref{lem:rational-direction}. The shear and the determinant argument are given in Section~\ref{sec:cover}. The main novelty of the paper is the coefficient-packing argument of Section~\ref{sec:packing}, from which we deduce Lemma~\ref{lem:rational-direction} in Section~\ref{sec:directions}. In Section~\ref{sec:counting}, we count the number of lattice points and derive Theorem~\ref{thm:main}. 

In Section~\ref{sec:bv} we give the modifications needed for Theorem~\ref{thm:bv}. Section~\ref{sec:endpoint}, which can be read independently, contains the example showing that the factor $N^\varepsilon$ cannot be removed. Finally, in Section~\ref{sec:c3-comparison} we return to the $C^3$ case and prove Theorem~\ref{thm:c3}.

\subsection{Choice of parameters}\label{sec:parameters}

Given $\varepsilon>0$, we choose the parameters in the following order.
\begin{enumerate}
\item Fix $0<\tau<\min(\frac{\varepsilon}{10},\frac{1}{20})$ and $0<\eta<\frac{\tau}{10}$.
\item Choose $D=D(\tau)\ge2$ large enough so that each short group lies on the zero set of a nonzero polynomial $Q\in\Z[X,Y]$ of degree at most $D$ (Proposition~\ref{prop:cover}).
\item Choose $j=j(D,\eta)>D$ large enough for the coefficient estimate in Lemma~\ref{lem:coefficients}.
\item Finally, take $L_0>Dj$. As we show in Section~\ref{sec:cover}, some absolutely irreducible factor $\Phi$ of $Q$, of degree $2\le e\le D$, then vanishes at more than $ej$ points of the group.
\end{enumerate}
All these parameters depend only on $\varepsilon$. We may assume that $N\ge N_0(\varepsilon)$ throughout, since otherwise the trivial bound $S_N(f)\le\lfloor N\rfloor+1$ suffices.

\subsection{Notation}\label{sec:notation}

We write $A\lesssim B$ if $A\le CB$ for some constant $C>0$, and $A\sim B$ if both $A\lesssim B$ and $B\lesssim A$. We also use the notation $A=O(B)$ to mean the same thing as $A\lesssim B$. We use $A\ll B$ in the sense that $A=o(B)$ as $N\to\infty$. Subscripts indicate the parameters on which the implied constant may depend.

For a finite set $S$ we denote its cardinality by $\#S$. A dyadic range is an interval $[2^k,2^{k+1})$ with $k\in\Z$. All polynomial degrees are total degrees. We denote by $\mathcal P_j$ the space of real polynomials in two variables of degree at most $j$ and put $n_j=\dim\mathcal P_j=\binom{j+2}{2}$.

For a matrix $A$, we write $A_{J,:}$ and $A_{:,I}$ for the submatrices consisting of the rows indexed by $J$ and the columns indexed by $I$, respectively, with indices taken in increasing order. $J$ refers to an index set in Section \ref{sec:packing} and a subinterval of $[0,1]$ elsewhere.

Unless otherwise indicated, $t$ denotes a real variable whose meaning may vary from section to section.

\subsection{Acknowledgements} This project is supported by the National Key Research and Development Program of China No. 2022YFA1007200. M. C. was partially supported by a grant from the National Research Agency (ANR) under the France 2030 program, reference ANR-25-CFFS-0012. Y. X. is supported by Zhejiang Provincial Natural Science Foundation of China under Grant No. LR25A010001, and NSFC Grant No. 12571107.

\subsection{AI usage} The main progress began when the authors asked ChatGPT 6.1 Sol whether the exponent $\frac{3}{5}$ in Swinnerton-Dyer's argument~\cite{SD74} is sharp---specifically, to either find an example showing that all parameters in Swinnerton-Dyer's paper can be achieved or to improve the method. This led to a determinant method and coefficient-packing argument giving the exponent $\frac{4}{7}$ in the $C^3$ case. After ChatGPT 6.2 Astra was released, the authors asked it to improve that result, which produced the argument presented here. The authors then rewrote the paper from their own understanding and perspective as analysts. Antigravity was used to check for typos and polish the writing. After finalizing the manuscript, we formally verified Theorems~\ref{thm:main}, \ref{thm:bv} and \ref{thm:c3}, together with Proposition~\ref{prop:endpoint}, in Lean~4 with the assistance of ChatGPT 6.3 Astra. The formalization is available at \url{https://github.com/mingfengchen99/ConvexLattice}.

\section{Small curvature and short groups}
\label{sec:short-groups}

In this section, we deal with points with curvature $\le \kappa$ by a simple geometric observation and then reduce the problem to counting short groups of lattice points. We shall only need the bounds in \eqref{eq:physical} and the strict convexity of $F$.

\subsection{Counting points with small curvature}

We begin by recalling the classical triangle argument. Consider three lattice points $(X_i,Y_i)$, $i=1,2,3$, on the graph of $F$ with $X_1<X_2<X_3$. Write
\[
 \Delta X_i=X_{i+1}-X_i,\qquad \Delta Y_i=Y_{i+1}-Y_i,\qquad i=1,2,
\]
and put $h=X_3-X_1$. The determinant
\[
 A=\Delta X_1\Delta Y_2-\Delta X_2\Delta Y_1
\]
is twice the area of the triangle and is a positive integer by strict convexity. Since $\Delta X_1\Delta X_2\le h^2/4$, the mean value theorem gives
\begin{equation}\label{eq:triangle-area}
 1\le A=\Delta X_1\Delta X_2\left(\frac{\Delta Y_2}{\Delta X_2}-\frac{\Delta Y_1}{\Delta X_1}\right)\le\frac{h^3}{4}\sup_{[X_1,X_3]}F''.
\end{equation}

Using $F''\le N^{-1}$, we see that any interval of length $N^{\frac{1}{3}}$ contains at most two lattice points, giving the familiar bound $S_N(f)\lesssim N^{\frac{2}{3}}$. To obtain a bound of order $\sqrt N$ by the same argument, we would like to take $h=\sqrt N$, which suggests the cutoff $F''=N^{-\frac{3}{2}}$, or equivalently $f''=N^{-\frac{1}{2}}$.

\begin{lemma}\label{lem:small-curvature}
There are $O(\sqrt N)$ lattice points on the rescaled graph of $f$ with $f''(X/N)\le N^{-1/2}$.
\end{lemma}

\begin{proof}
Suppose there are three such points with horizontal coordinates $X_1<X_2<X_3$ and span $h=X_3-X_1\le\sqrt N$. We only know that $F''\le N^{-\frac{3}{2}}$ at these points, whereas in \eqref{eq:triangle-area} we need a bound on the whole interval. But since $|F'''|\le N^{-2}$, we have
\[
 0\le F''(X)\le F''(X_1)+hN^{-2}\le 2N^{-\frac{3}{2}}, 
 \quad \text{where }X_1\le X\le X_3.
\]
It follows from \eqref{eq:triangle-area} that
\[
 1\le A\le\frac{h^3}{2N^{3/2}}\le\frac12,
\]
a contradiction. Partitioning $[0,N]$ into intervals of length at most $\sqrt N$ proves the lemma.
\end{proof}

Notice that $A$ is the determinant of the $3\times3$ matrix with rows $(1,X_i,F(X_i))$, $i=1,2,3$. In Section~\ref{sec:cover} we replace $1,X,Y$ by all monomials $X^iY^r$ up to a fixed higher degree and again make use of the fact that the determinant is an integer.
\subsection{Dyadic decomposition of the curvature}

We now fix a dyadic $\rho$ with $\frac{1}{2} N^{-\frac{1}{2}}<\rho\le1$ and count
the remaining points for which $\rho\le f''(X/N)<2\rho$.
As in Section~\ref{sec:statement}, take $L_0$ successive points at
a time, starting on the left. If there are $m$ long groups with span $>H$, then $mH\le N$, since the intervals they lie in are disjoint. We can therefore set aside
the long groups and the possibly incomplete last group at a cost of
at most $L_0(1+N/H)$ points for each of the $O(\log N)$ choices of $\rho$.

What matters for the choice of variables $H,\kappa$ is that $H/N$ is small compared with $\kappa$ and thus $\rho$. In fact, if $X_0$ is the first $x$-coordinate of
a short group of span $h$, then for $X_0\le X\le X_0+h$,
\[
 \left|\frac{F''(X)}{F''(X_0)}-1\right|
 \le \frac{h\|F'''\|_\infty}{F''(X_0)}
 \le \frac{H}{N\rho}\le 2N^{-\tau}.
\]
In particular,
\begin{equation}\label{eq:curvature-comparable}
 f''(X/N)\sim\rho,\quad F''(X)\sim \frac{\rho}{N}
\end{equation}
for $X_0\le X\le X_0+h$ in the short group.

\section{An equation for each short group}
\label{sec:cover}

We apply the determinant method of Bombieri and Pila~\cite{BP89} to construct a nonzero polynomial, of degree independent of $N$, that vanishes at every point of a short group. For an exposition of the method, see Bloom and Lichtman~\cite[Sections~2--3]{BL25}.

\subsection{Matching the cubic coefficient by a shear}

For the determinant argument, we would like to find a low-degree polynomial that takes small values along the graph. The usual quadratic Taylor approximation leaves an error of order $x^3$. One could of course include the cubic term to obtain an error of order $x^4$. However, we can also achieve the same order of approximation with a quadratic equation by a suitable horizontal shear. 

With $\sigma=F'(X_0)$, take
\[
x=X-X_0,\qquad y=Y-F(X_0)-\sigma x.
\]
On the interval $0\le x\le h$, Taylor's formula gives
\begin{equation}\label{eq:cubic-taylor}
y=ax^2+bx^3+O\left(\frac{x^4}{N^3}\right),
\end{equation}
where $a=\frac{F^{(2)}(X_0)}{2}\sim\frac{\rho}{N}$, $b=\frac{F^{(3)}(X_0)}{6}=O(N^{-2})$, and the error estimate follows from \eqref{eq:scaled-lipschitz}.

\begin{figure}[htbp]
\centering
\definecolor{shearcurve}{RGB}{44,75,163}
\definecolor{shearink}{RGB}{38,38,38}
\definecolor{shearshift}{RGB}{145,30,61}
\begin{tikzpicture}[
    x=46mm,y=34mm,font=\small,line cap=round,line join=round,>=stealth,
    axes/.style={->,black!75,line width=.4pt},
    arcplot/.style={shearcurve,line width=1.1pt},
    reference/.style={shearink,line width=.7pt,dash pattern=on 3pt off 2pt},
    motion/.style={->,shearshift,line width=.64pt,shorten >=.75pt},
    gap/.style={shearshift,line width=.8pt},
    declare function={pre(\t)=\t-.17*\t*\t-.035*\t*\t*\t;
                      post(\t)=pre(\t)+.17*\t*\t;}
]
\def\panelshift{1.55}
\foreach \offset/\horizontal/\vertical/\heading in
    {0/x/y/Before the shear,\panelshift/u/v/After the shear}{
    \begin{scope}[shift={(\offset,0)}]
        \node at (.605,1.26) {\heading};
        \draw[axes] (0,0) -- (1.235,0) node[right] {$\horizontal$};
        \draw[axes] (0,0) -- (0,1.095) node[above] {$\vertical$};
    \end{scope}
}
\begin{scope}[shift={(\panelshift,0)}]
    \draw[black!40,line width=.55pt] plot[domain=0:1,samples=55] ({pre(\x)},{\x*\x});
\end{scope}

\foreach \offset/\abscissa/\coord/\order in {0/pre/x/3,\panelshift/post/u/4}{
    \begin{scope}[shift={(\offset,0)}]
        \pgfmathsetmacro{\tipX}{\abscissa(1)}
        \pgfmathsetmacro{\tipY}{\tipX*\tipX}
        \fill[shearcurve!12] plot[domain=0:1,samples=55] ({\abscissa(\x)},{\x*\x})
            -- plot[domain=\tipX:0,samples=55] (\x,{\x*\x}) -- cycle;
        \draw[arcplot] plot[domain=0:1,samples=55] ({\abscissa(\x)},{\x*\x});
        \draw[reference] plot[domain=0:\tipX,samples=55] (\x,{\x*\x});
        \draw[gap] (\tipX,\tipY) -- (\tipX,1) node[midway,right=2pt] {$O(\coord^{\order})$};
        \fill[shearink] (\tipX,\tipY) circle (1.25pt);
        \fill[shearcurve] (\tipX,1) circle (1.45pt);
    \end{scope}
}
\node[shearink,anchor=west] at (.695,.37) {$y=ax^2$};
\begin{scope}[shift={(\panelshift,0)}]
    \node[shearink,anchor=west] at (.695,.37) {$v=au^2$};
    \foreach \t in {.51,.66,.79,.90,1}
        \draw[motion] ({pre(\t)},{\t*\t}) -- ({post(\t)},{\t*\t});
    \node[shearshift,above] at (.88,1) {$\gamma y$};
\end{scope}
\end{tikzpicture}
\caption{The horizontal shear $u=x+\gamma y$, \, $v=y$ removes the cubic term.}
\label{fig:horizontal-shear}
\end{figure}
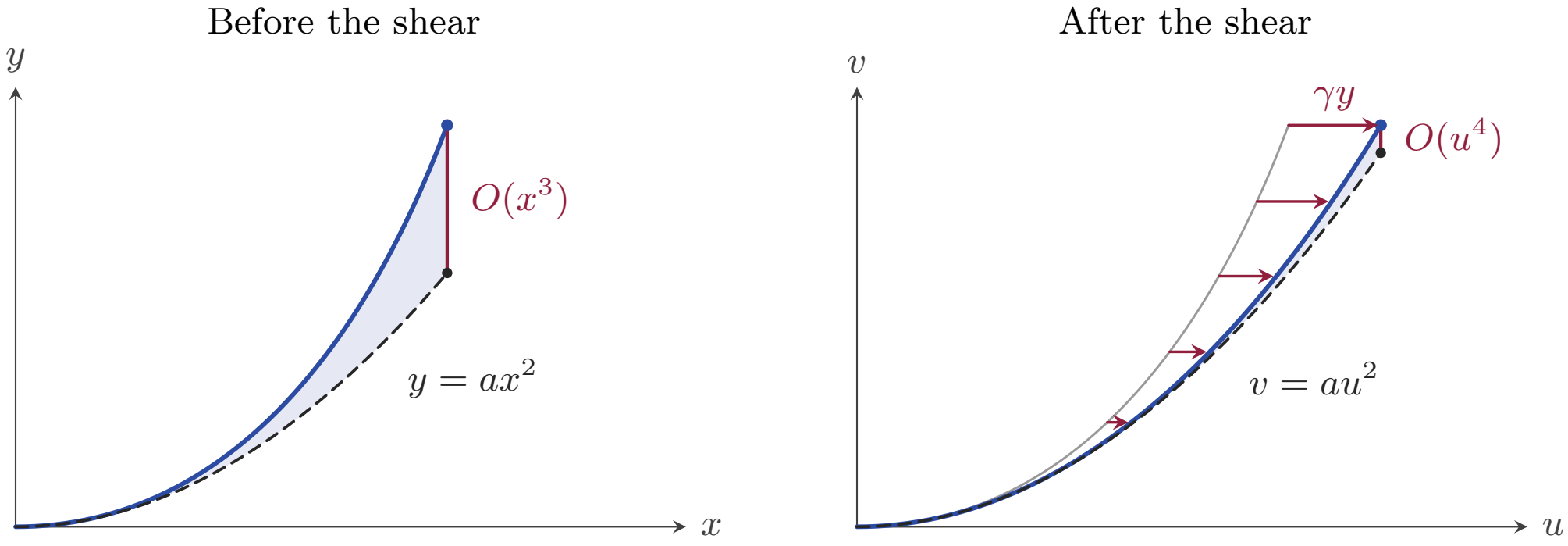

To obtain a fourth-order error term in $x$, in the special case $b=0$, we can work with $x,y$ directly. When $b\neq 0$, in view of $xy=ax^3+O(x^4/N^2)$, it is natural to subtract $\frac{b}{a}\cdot xy$ in \eqref{eq:cubic-taylor}. Completing the square leads to the horizontal shear (see Figure~\ref{fig:horizontal-shear})
\begin{equation}\label{eq:shear}
u=x+\gamma y,\quad v=y,\quad \gamma=\frac{b}{2a^2},
\end{equation}
which has determinant $1$.
Expanding the square gives
\begin{equation}\label{eq:shear-identity}
v-au^2=(y-ax^2-bx^3)-\frac ba(xy-ax^3)-a(\gamma y)^2.
\end{equation}
As $\big|\frac{b}{a}\big|\lesssim \frac{1}{\rho N}$, the second term is $O\big(\frac{x^4}{\rho N^3}\big)$. For the third term, integrating \eqref{eq:curvature-comparable} twice gives $|y|\lesssim\rho x^2/N$, and thus
\[
|\gamma y|\lesssim\frac{x^2}{\rho N},\qquad a(\gamma y)^2\lesssim\frac{x^4}{\rho N^3}.
\]
Thus the removal of the cubic term costs us at most a factor of $1/\rho$ in the fourth-order error. Since $\frac{x}{\rho N}\lesssim N^{-\tau}$, we have $|u|\lesssim h$. To denote the error term, we write
\begin{equation}\label{eq:tube-scales}
E=C\frac{h^4}{\rho N^3},
\end{equation}
where $C$ is chosen so that $|v-au^2|\le E$ for $0\le x\le h$. Compared with \eqref{eq:cubic-taylor}, we have obtained a quadratic expression with error of fourth-order in $x$ through a simple shear. 

\subsection{An adapted polynomial basis} \label{adapted basis subsec}

Let $q=ah^2$ and $P=\sqrt{\frac{E}{a}}$, so that $aP^2=E$. With
\[
U=\frac{u}{h},\quad V=\frac{v}{q},\quad z=\frac{v-au^2}{E}
\]
we have $|U|\lesssim1$, $|z|\le1$ and
\begin{equation}\label{eq:normal-relation}
U^2=V-\delta z,\quad \text{where } \delta=\frac{E}{q}=\Big(\frac{P}{h}\Big)^2\sim\Big(\frac{h}{\rho N}\Big)^2\lesssim N^{-2\tau}.
\end{equation}
In particular $|V|\lesssim1$.

Recall that $\mathcal P_j$ denotes the space of real polynomials in two variables $U,V$ (or $X,Y$) of degree at most $j$. To see how to make use of \eqref{eq:normal-relation}, let us first consider the case $j=2$. In the coordinates $U,V$, the usual basis of $\mathcal P_2$ is given by
\[
 1,\ U,\ V,\ U^2,\ UV,\ V^2.
\]
Note that although $U^2$ and $V$ may both have size one, their difference $U^2-V=-\delta z$ is small. Thus in the evaluation matrix $\mathsf A$ below, imagine $X,Y$ are replaced by $U,V$. By subtracting the third column from the fourth, we can take out a factor $-\delta$ for its determinant. If we can take out a large power of $\delta$, then the determinant should be small, and thus $0$ since it is also an integer. This is the motivation behind the change of basis and the spirit of the determinant method. 

For a general $j$, let $i=2\ell+\nu$, where $\nu\in\{0,1\}$. In place of each monomial $U^iV^r$, $i+r\le j$, we write
\[
 (U^2-V)^\ell U^\nu V^r=(-\delta)^\ell z^\ell U^\nu V^r.
\]
This leads us to consider the family
\[
 \mathcal B_j=\{z^\ell U^\nu V^r:2\ell+\nu+r\le j,\ \nu\in\{0,1\},\ \ell,r\ge0\}.
\]

\begin{lemma}[Adapted basis]\label{lem:adapted-basis}
The family $\mathcal B_j$ is a basis of $\mathcal P_j$, and we call it the adapted basis. Let $G_j$ be the matrix taking the ordinary basis in $X,Y$ to the adapted basis.  Then
\begin{equation}\label{eq:adapted-volume}
\mathcal V_j:=|\det G_j|^{-1}=(qP)^{S_j}\big( \frac{h}{P}\big)^{p_j},
\end{equation}
where $S_j=\binom{j+2}{3}$ and $p_j=\lfloor \frac{(j+1)^2}{4}\rfloor$. Here, $G_j$ is also the matrix taking adapted coefficients to ordinary coefficients in $X,Y$.
\end{lemma}

\begin{proof}
For each $i+r\le j$, we write $i=2\ell+\nu$ with $\nu\in\{0,1\}$. The representation is unique. The term of highest degree in $z^\ell U^\nu V^r$ is
\begin{equation}\label{adapted base}
(-1)^\ell\frac{u^iv^r}{P^{2\ell}h^\nu q^r}.
\end{equation}
Thus in order of increasing degree for the two bases, we have a triangular matrix with nonzero diagonal. It suffices to compute in $u,v$, since each translation from $X,Y$ to $x,y$ or shear from $x,y$ to $u,v$ has determinant one on $\mathcal P_j$, as one sees by ordering the monomials by the power of the variable being changed.

In terms of the determinant, each pair $(i,r)$ contributes $P^i q^r$ to $\mathcal V_j$, with an extra factor $\frac{h}{P}$ if $i$ is odd. Thus \eqref{eq:adapted-volume} follows from
\[
\sum_{i+r\le j}i=\sum_{i+r\le j}r=\binom{j+2}{3},\qquad \sum_{\substack{i\le j\\i\ \mathrm{odd}}}(j-i+1)=\left\lfloor\frac{(j+1)^2}{4}\right\rfloor.
\]
\end{proof}

\subsection{The determinant argument}

We now return to the determinant argument in Section~\ref{sec:short-groups}, this time using polynomials of degree at most $D$.

\begin{proposition}\label{prop:cover}
For a sufficiently large fixed integer $D$ depending on $\tau$, every short group of $L_0$ points lies on the zero set of a nonzero integer polynomial of degree at most $D$.
\end{proposition}

\begin{proof}
Recall that there are $n_D=\dim\mathcal P_D=\binom{D+2}{2}$ monomials in $X,Y$ of total degree at most $D$. Since $j>D\ge2$, our choice of $L_0$ gives
$
 L_0>Dj\ge D(D+1)\ge n_D.
$
Pick any $n_D$ points $(X_k,Y_k)$ from the group and consider the evaluation matrix
\[
 \mathsf A=
 \begin{pmatrix}
  1&X_1&Y_1&X_1^2&X_1Y_1&Y_1^2&\cdots\\
  1&X_2&Y_2&X_2^2&X_2Y_2&Y_2^2&\cdots\\
  \vdots&\vdots&\vdots&\vdots&\vdots&\vdots&\ddots\\
  1&X_{n_D}&Y_{n_D}&X_{n_D}^2&X_{n_D}Y_{n_D}&Y_{n_D}^2&\cdots
 \end{pmatrix},
\]
whose columns correspond to the ordinary monomials in $(X,Y)$ of degree at most $D$, ordered first by total degree and then by increasing powers of $Y$. For $D=1$, $\det\mathsf A$ is the determinant $A$ in Section~\ref{sec:short-groups}.

The determinant is an integer since the entries of $\mathsf A$ are integers. Thus to generate a polynomial that vanishes on the lattice points, it suffices to show that $|\det\mathsf A|<1$. By definition of $G_D$, the columns of $\mathsf A G_D$ consist of the values of the adapted basis elements at the chosen points. Since $U,V,z$ are bounded on the arc and $D$ is fixed, we have $|\det(\mathsf A G_D)|\lesssim_D1$. Hence
\[
 |\det\mathsf A|=\mathcal V_D|\det(\mathsf A G_D)|
 \lesssim_D\mathcal V_D.
\]

Since $q\sim\frac{\rho h^2}{N}$ and $P\sim \frac{h^2}{\rho N}$, we have
\[
 qP\sim\frac{h^4}{N^2}.
\]
In particular, $qP$ is of order one when $h=\sqrt N$, which explains our choice of the cutoff $H=N^{\frac{1}{2}-\tau}$. For later use, put
\begin{equation}\label{eq:determinant-scale}
 K=(qP)^2=ah^4E\sim\frac{h^8}{N^4}\lesssim N^{-8\tau}.
\end{equation}
Since $\frac{h}{P}\sim \frac{\rho N}{h}\lesssim N$, it follows from Lemma~\ref{lem:adapted-basis} that
\[
 \mathcal V_D=(qP)^{S_D}\big( \frac{h}{P} \big)^{p_D}
 \lesssim_D N^{-4\tau S_D+p_D}.
\]
Recall that $S_D$ grows cubically in $D$, whereas $p_D$ grows only quadratically. We can therefore choose $D$ sufficiently large in terms of $\tau$ so that $-4\tau S_D+p_D<0$. For this choice of $D$ and all sufficiently large $N$, we have $|\det\mathsf A|<1$ and hence $\det\mathsf A=0$.

As this holds for any choice of $n_D$ points, all the $n_D\times n_D$ minors of the evaluation matrix for the $L_0$ points vanish. Here, one can think of the evaluation matrix by enlarging the number of rows to $L_0$ in $\mathsf A$. Hence its columns are linearly dependent over $\Q$. Taking the coefficients in a nontrivial relation to be integers $c_{ir}$, we obtain a nonzero polynomial
\[
 Q(X,Y)=\sum_{i+r\le D}c_{ir}X^iY^r\in\Z[X,Y]
\]
that vanishes at every point of the group.
\end{proof}
\subsection{Passing to an irreducible factor}

Let $Q$ be the polynomial given by Proposition~\ref{prop:cover}. In Section~\ref{sec:packing} we shall need an absolutely irreducible (which means irreducible over $\mathbb C$) factor $\Phi$ of $Q$ of degree $e$ which vanishes at $M>ej$ points of the group. The condition $M>ej$ ensures that, by B\'ezout's Theorem, any polynomial of degree at most $j$ vanishing at these $M$ points is divisible by $\Phi$. 

Before the reduction, we state the celebrated B\'ezout's Theorem. 

\begin{theorem}[B\'ezout, affine plane bound
{\cite[Theorem~0.1]{G12}}]\label{thm:bezout}
Let $\mathbb K=\Q$ or $\C$, and let $\Psi_1,\Psi_2\in\mathbb K[X,Y]$ have positive total degrees $d_1,d_2$. If $\Psi_1$ and $\Psi_2$ have no common nonconstant factor in $\mathbb K[X,Y]$, then they have at most $d_1d_2$ distinct common zeros in $\mathbb K^2$.
\end{theorem}

Now we write $\Phi_1,\ldots,\Phi_s$ for the distinct irreducible factors of $Q$ over $\C$ with $e_i=\deg\Phi_i$, and let $M_i$ be the number of points of the group on $\Phi_i=0$. Recalling that $L_0>Dj$ and noting that $\sum_i e_i\le\deg Q\le D$, we have
\[
 \sum_{i=1}^s M_i\ge L_0>Dj\ge j\sum_{i=1}^s e_i.
\]
Thus $M_i>je_i$ for some $i$ by pigeonholing. Write $\Phi=\Phi_i$, $e=e_i$ and $M=M_i$. This is the irreducible factor that we will be using in Section~\ref{sec:packing}. Since $M>ej\ge j>2$, strict convexity rules out the linear case $e=1$. 

Let us now see why $\Phi$ can be taken to have integer coefficients. If $\Psi$ has degree at most $e$ and vanishes at the same $M$ points as $\Phi$, then $\Phi$ divides $\Psi$ by B\'ezout's Theorem and the fact that $M>ej\ge e^2$. Hence $\Psi=c\Phi$. In other words, the $M\times n_e$ matrix
\[
 \bigl(X_k^aY_k^b\bigr)_{1\le k\le M,\,a+b\le e}
\]
has rank $n_e-1$ over $\C$, where $(X_k,Y_k)$ are the $M$ points under consideration. As the entries are integers, the rank over $\Q$ is also $n_e-1$. We may thus take $\Phi\in\Z[X,Y]$ and furthermore to be primitive (which means the greatest common divisor of the coefficients is $1$).

\section{Coefficient packing}
\label{sec:packing}

In this section we bound the coefficients of $\Phi$ in the adapted basis. We shall use this bound in Section~\ref{sec:directions} to approximate the initial slope $\sigma=F'(X_0)$ by a rational number $\frac{s}{r}$.

Fix a short group and let $\Phi$ be as in Section~\ref{sec:cover}. Thus $\Phi\in\Z[X,Y]$ is primitive and absolutely irreducible with degree $e$, and $\Phi$ vanishes at $M>ej$ points of the group. Write
\[
 \Phi=\sum_{b\in\mathcal B_e}c_b b,\qquad
 W=\max_{b\in\mathcal B_e}|c_b|
   =\|G_e^{-1}\operatorname{coeff}(\Phi)\|_\infty,
\]
where $\operatorname{coeff}(\Phi)$ is the column of ordinary monomial coefficients of $\Phi$. Recall also that $K=(qP)^2$. Here is the main result of this section.

\begin{lemma}[Coefficient bound]\label{lem:coefficients}
Given $\eta>0$, if $j$ is chosen sufficiently large in terms of $D$ and $\eta$, then
\begin{equation}\label{eq:quotient-coeff}
 W\lesssim_{D,\eta} N^\eta K^{\frac{e}{2}}.
\end{equation}
\end{lemma}
The rest of the section is devoted to the proof of Lemma \ref{lem:coefficients}. 

To estimate $W$, we consider the multiples of $\Phi$ of degree at most $j$. Write $n=n_j$ and $k=n_{j-e}$. Since multiplication by $\Phi$ is injective in $\mathbb Z[X,Y]$, we have $\dim(\Phi\mathcal P_{j-e})=k$. Put
\[
 m:=\dim(\mathcal P_j/\Phi\mathcal P_{j-e})=n-k.
\]
The $k$ polynomials $X^iY^r\Phi$ with $i+r\le j-e$ form a basis of $\Phi\mathcal P_{j-e}$. We shall see that this is precisely the space of polynomials in $\mathcal P_j$ vanishing at the $M$ points under consideration.

\subsection{The multiplication and evaluation matrices}
\label{sec:bounded-evaluation}

In the ordinary monomial bases in $X,Y$, the multiplication map by $\Phi$ from $\mathcal P_{j-e}$ to $\mathcal P_j$ is represented by an integer matrix $B_\Phi\in\Z^{n\times k}$ whose columns are the coefficient vectors of the $k$ polynomials $X^iY^r\Phi$.

For each subset $J\subset\{1,2,\ldots,n\}$ with $|J|=k$, we can consider the $k\times k$ submatrix $(B_\Phi)_{J,:}$ of $B_\Phi$ with row indices in $J$, and define
\[
 \Gamma_J=\det\bigl((B_\Phi)_{J,:}\bigr).
\]
When we run over all the $k\times k$ minors, we have 
\begin{lemma} \label{gcd 1}
\[
 \gcd_{|J|=k}\Gamma_J=1.
\]
\end{lemma}
\begin{proof}
Suppose that a prime $p$ divides all the $\Gamma_J$, then the columns of $B_\Phi$ are linearly dependent modulo $p$. Let $\overline\Phi$ be the reduction of $\Phi$ modulo $p$. Thus $\overline\Phi \Psi=0$ for some nonzero $\Psi\in\mathbb F_p[X,Y]$ of degree at most $j-e$. This implies $\overline\Phi=0$, contrary to the primitivity of $\Phi$.    
\end{proof}

Now consider the evaluation map on $\mathcal{P}_j$ at the $M$ lattice points on $\Phi=0$. We claim that the kernel of this is $\Phi\mathcal P_{j-e}$. One inclusion is clear. For the other, let $G\ne0$ belong to the kernel with degree $\le j$. Since $\Phi$ is absolutely irreducible and $M>ej$, B\'ezout's Theorem (Theorem~\ref{thm:bezout}) gives $G=\Phi \Psi$ over $\C$. As $G=\Phi\overline \Psi$ as well where $\overline{\Psi}$ is the complex conjugate of $\Psi$, we have $\Psi=\overline \Psi$ and $\deg \Psi\le j-e$. Thus $\Psi\in\mathcal P_{j-e}$. Hence the rank of the evaluation map at the $M$ points is $n-k=m$, which also tells us that $M\ge m$. 

\begin{remark}
The term ``packing'' in the coefficient-packing argument comes from this fact. We pack $M>ej$ lattice points on $\Phi=0$, which leads to the conclusion that the rank is $m$, and thus the remaining estimates.     
\end{remark}

We may therefore choose $m$ points from the $M$ lattice points on $\Phi=0$, and denote them by $(X_\ell,Y_\ell)$, $1\le\ell\le m$. We write, by abuse of notation, 
\[
 \mathsf A=\bigl(X_\ell^iY_\ell^r\bigr)_{1\le\ell\le m,\,i+r\le j}
 \in\Z^{m\times n}.
\]
Moreover, by the above argument, we can assume that $\mathsf A$ has rank $m$. 

Let $I\subset \{1,2,\ldots,n\}$ be the index set of some columns of $\mathsf A$ with $|I|=m$ and $I^c$ be its complement in $\{1,2,\ldots,n\}$. Put
\[
 \mathsf A_I=\mathsf A_{:,I},\qquad
 \Delta_I=\det\mathsf A_I.
\]
Thus $\mathsf A_I$ is the $m\times m$ submatrix of $\mathsf A$ with columns indexed by $I$. 

We have $\mathsf A B_\Phi=0$, since $\Phi(X_\ell,Y_\ell)=0$ for $1\le\ell\le m$. Moreover, $\dim\ker\mathsf A=n-m=k=\\ \operatorname{rank}B_\Phi$. Hence
\begin{equation}  \label{ker=im}
 \ker\mathsf A=\operatorname{im}B_\Phi.   
\end{equation}
In other words, the row space of $\mathsf A$ and the column space of $B_\Phi$ are orthogonal complements in $\R^n$. We shall use this fact to compare the volumes spanned by the rows of $\mathsf A$ and the columns of $B_\Phi$.

\subsection{Comparison between volumes of $\mathsf A$ and $B_\Phi$}

In this subsection, we use the relation \eqref{ker=im} and complementary minors to establish an equation between the row volume of $\mathsf A$ and the column volume of $B_{\Phi}$. After that, we turn it into an inequality based on Lemma \ref{gcd 1}, and we will see that the row volume can be easily bounded. 

\begin{lemma}[Complementary minors]\label{lem:complementary-minors}
Let $n=m+k$. Over a field $\mathbb F$, let $\mathsf A\in\mathbb F^{m\times n}$ and $\mathsf B\in\mathbb F^{n\times k}$ have ranks $m$ and $k$, respectively, with $\mathsf A\mathsf B=0$. If $R\in\mathbb F^{n\times m}$ is a right inverse of $\mathsf A$, then the square matrix $S=[\,R\;\;\mathsf B\,]$ is invertible. Moreover, for every $I=\{i_1,\ldots,i_m\}$ with $1\le i_1<\cdots<i_m\le n$, we have
\begin{equation}\label{eq:complementary-minors}
  \det\mathsf A_I=\lambda\varepsilon_I\det\mathsf B_{I^c,:}, 
\end{equation}
where
\[
\lambda=(\det S)^{-1},\quad
  \varepsilon_I=(-1)^{\sum_{\ell=1}^m(i_\ell-\ell)}.
\]
\end{lemma}

\begin{proof}
A right inverse $R$ exists since $\mathsf A$ has full row rank. If $Ru+\mathsf Bv=0$, applying $\mathsf A$ on the left gives $u=0$, because $\mathsf A R=I_m$ and $\mathsf A\mathsf B=0$. The linear independence of the columns of $\mathsf B$ then gives $v=0$. Hence $S$ is invertible.

Now let $E_I\in\mathbb F^{n\times m}$ be the matrix with standard basis columns $e_{i_1},\ldots,e_{i_m}$. Since $\mathsf A E_I=\mathsf A_I$ and $\mathsf A R\mathsf A_I=\mathsf A_I$ as well, the columns of $E_I-R\mathsf A_I$ lie in $\ker\mathsf A=\operatorname{im}\mathsf B$. Thus $E_I=R\mathsf A_I+\mathsf B T_I$ for some $T_I\in\mathbb F^{k\times m}$, or equivalently,
\[
 [\,E_I\;\;\mathsf B\,]
 =S\begin{pmatrix}
 \mathsf A_I&0\\ T_I&I_k
 \end{pmatrix}.
\]
Expanding the determinant on the left along its first $m$ columns gives $\varepsilon_I\det\mathsf B_{I^c,:}$, while the determinant on the right is $(\det S)\det\mathsf A_I$. Equating the two gives \eqref{eq:complementary-minors}.
\end{proof}

The complementary-minor identity can also be viewed as Jacobi's inverse-matrix formula, since $\mathsf A S=[\,I_m\;\;0\,]$~\cite[Lemma~A.1(e)]{CSS13}, or geometrically as the relation between the primal and dual Pl\"ucker coordinates of the kernel space~\cite[\S~2]{PR24}.

We apply Lemma~\ref{lem:complementary-minors} over $\Q$ to $\mathsf A$ and $\mathsf B=B_\Phi$ in \eqref{ker=im}. Choose a rational right inverse $R$ of $\mathsf A$ and put $S=[\,R\;\;B_\Phi\,]$. Then
\[
 \Delta_I=\lambda\varepsilon_I\Gamma_{I^c},\qquad
 \lambda=(\det S)^{-1}.
\]
We now use the primitivity of $\Phi$. If $\lambda=u/v$ with $(u,v)=1$ and $v>0$, then $v\mid\Gamma_{I^c}$ for every $I$, since $\Delta_I$ is an integer. As $I$ runs through the $m$-element sets, $I^c$ runs through all the $k$-element sets. Hence $v=1$ by Lemma \ref{gcd 1}, and so
\[
 \lambda\in\Z\setminus\{0\},\qquad |\lambda|\ge1.
\]

Let us now return to the geometric interpretation of the complementary-minor identity. For a real matrix $T$, define its row and column volumes by
\[
 \operatorname{vol}_{\rm row}(T)=\sqrt{\det(TT^{\mathsf T})},
 \qquad
 \operatorname{vol}_{\rm col}(T)=\sqrt{\det(T^{\mathsf T}T)}.
\]
These are the volumes of the parallelepipeds spanned by the rows and by the columns of $T$, respectively. To express them in terms of minors we use the following lemma.

\begin{lemma}[Cauchy--Binet for Gram matrices]\label{lem:gram-determinant}
Let $T\in\R^{m\times n}$ with $1\le m\le n$. For each set $I$ of $m$ column indices of $T$, let $T_I$ be the submatrix formed by the columns indexed by $I$ in increasing order. Then
\[
 \det\big(TT^{\mathsf T}\big)=\sum_{|I|=m}\big(\det T_I\big)^2.
\]
\end{lemma}

This follows by applying the Cauchy--Binet formula to $T$ and $T^{\mathsf T}$ (see~\cite[Eq.~(1.3)]{CSS09} and~\cite[\S~1]{K13}). For completeness, we give a proof at the end of this section.

For real matrices $\mathsf A$ and $\mathsf B$ as in Lemma~\ref{lem:complementary-minors}, squaring \eqref{eq:complementary-minors} and summing over $I$ gives
\[
 \sum_{|I|=m}(\det\mathsf A_I)^2
 =|\lambda|^2\sum_{|J|=k}(\det\mathsf B_{J,:})^2.
\]
Applying Lemma~\ref{lem:gram-determinant} to $\mathsf A$ and $\mathsf B^{\mathsf T}$ and taking square roots, we obtain
\[
 \operatorname{vol}_{\rm row}(\mathsf A)
 =|\lambda|\operatorname{vol}_{\rm col}(\mathsf B).
\]

We now return to the adapted basis with $\mathsf A$ and $B_\Phi$ in \eqref{ker=im}, and recall that $G_j$ takes adapted coefficients to ordinary coefficients. Let
\[
 \mathsf A'=\mathsf A G_j,\quad
 B'=G_j^{-1}B_\Phi,\quad R'=G_j^{-1}R.
\]
Notice that $\mathsf A'B'=0$ and $\mathsf A'R'=I_m$. Thus the same volume identity holds for $\mathsf A'$ and $B'$, with $\lambda$ replaced by
\[
 \lambda'=(\det S')^{-1}=(\det G_j)\lambda,
\]
where $S'=[\,R'\;\;B'\,]=G_j^{-1}S$. Recalling that $\mathcal V_j=|\det G_j|^{-1}$, we thus obtain
\begin{equation}\label{eq:gram-volume-identity}
 \operatorname{vol}_{\rm row}(\mathsf A G_j)
 =\frac{|\lambda|}{\mathcal V_j}\operatorname{vol}_{\rm col}(B').
\end{equation}

The advantage of passing to the adapted basis is that the entries of $\mathsf A G_j$ are now bounded in terms of $j$. Indeed, these entries are simply the values of the adapted monomials at the $m$ selected points, where $|U|,|V|,|z|\lesssim1$ from Subsection \ref{adapted basis subsec}. It follows that
\[
 \operatorname{vol}_{\rm row}(\mathsf A G_j)\lesssim_j1.
\]
Since $|\lambda|\ge1$, \eqref{eq:gram-volume-identity} gives
\begin{equation}\label{eq:column-volume-upper}
 \operatorname{vol}_{\rm col}(B')\lesssim_j\mathcal V_j.
\end{equation}

\subsection{A lower bound for the column volume}
\label{sec:multiplication-volume}

It remains to bound $\operatorname{vol}_{\rm col}(B')$ from below in terms of $W$. So far we have changed the basis in $\mathcal P_j$ only. Making the same change in $\mathcal P_{j-e}$, we obtain the matrix
\[
 C_\Phi=G_j^{-1}B_\Phi G_{j-e},
\]
which represents the multiplication map by $\Phi$ in the adapted bases $\mathcal B_{j-e}, \mathcal{B}_j$.

Recall from \eqref{eq:normal-relation} that
\[
 U^2=V-\delta z.
\]
Thus, when multiplying two adapted monomials, we need only replace any occurrence of $U^2$ by $V-\delta z$. In particular, the entries of $C_\Phi$ are polynomials in $\delta$ and linear functions of the adapted coefficients of $\Phi$.

Let $C(\xi,\delta)$ denote the multiplication matrix corresponding to a polynomial with adapted coefficient vector $\xi\in\R^{n_e}$. Writing $\mathbf c$ for the adapted coefficient vector of $\Phi$, we have $C_\Phi=W C(\frac{\mathbf c}{W},\delta)$. Since $C_\Phi$ has $k$ columns,
\[
 \operatorname{vol}_{\rm col}(C_\Phi)
 =W^k\operatorname{vol}_{\rm col}\bigl(C\big(\frac{\mathbf c}{W},\delta\big)\bigr).
\]
It therefore suffices to bound $\operatorname{vol}_{\rm col}(C(\xi,\delta))$ from below uniformly for $\|\xi\|_\infty=1$ and $0< \delta\le1$.  

For each fixed $\delta>0$, multiplication by a nonzero polynomial is injective. The issue is that the corresponding column volume, even after normalizing the coefficients of the polynomial, might a priori tend to zero with $\delta$.

To see why this does not happen, observe that the multiplication rule $U^2=V-\delta z$ makes sense even when $\delta=0$. Indeed, for every $\delta\in[0,1]$ we have the ring isomorphism from
$\R[U,V,z]/(U^2-V+\delta z)$ to $\R[U,z]$, where
\[
[\Psi]\longmapsto \Psi(U,U^2+\delta z,z).
\]
Namely, we replace $V$ by $U^2+\delta z$ at each occurrence. The ring $\R[U,z]$ has no zero divisors. Moreover, the images of the adapted monomials
\[
 z^\ell U^\nu V^r\longmapsto z^\ell U^\nu(U^2+\delta z)^r
\]
have distinct leading monomials $z^\ell U^{2r+\nu}$ when ordered first by the power of $U$, since $\nu\in\{0,1\}$. They are therefore linearly independent even when $\delta=0$.

It follows that whenever $\|\xi\|_\infty=1$, multiplication by the corresponding polynomial is injective for every $\delta\in[0,1]$. Hence the columns of $C(\xi,\delta)$ are linearly independent and their volume is strictly positive. By continuity and compactness,
\[
 \mu_{j,e}:=
 \min_{\substack{\|\xi\|_\infty=1\\0\le\delta\le1}}
 \operatorname{vol}_{\rm col}\bigl(C(\xi,\delta)\bigr)>0.
\]
Consequently,
\[
 \operatorname{vol}_{\rm col}(C_\Phi)\ge\mu_{j,e}W^k.
\]

The rest of the work is to convert this lower bound into a lower bound for $\operatorname{vol}_{\rm col}(B')$. Since $B'=C_\Phi G_{j-e}^{-1}$, we have
\[
 (B')^{\mathsf T}B'
 =(G_{j-e}^{-1})^{\mathsf T}(C_\Phi^{\mathsf T}C_\Phi)G_{j-e}^{-1}.
\]
Taking determinants and recalling that $\mathcal V_{j-e}=|\det G_{j-e}^{-1}|$, we obtain
\begin{equation}\label{eq:multiples-volume}
 \operatorname{vol}_{\rm col}(B')
 =\mathcal V_{j-e}\operatorname{vol}_{\rm col}(C_\Phi)
 \gtrsim_{j,e}W^k\mathcal V_{j-e}.
\end{equation}
Comparing this with \eqref{eq:column-volume-upper} gives
\begin{equation}\label{eq:coefficient-volume-ratio}
 W^k\lesssim_{j,e}\frac{\mathcal V_j}{\mathcal V_{j-e}}.
\end{equation}

\begin{proof}[Proof of Lemma~\ref{lem:coefficients}]
It remains to estimate the volume ratio in \eqref{eq:coefficient-volume-ratio}. By \eqref{eq:adapted-volume},
\[
 \left(\frac{\mathcal V_j}{\mathcal V_{j-e}}\right)^{1/k}
 =(qP)^{(S_j-S_{j-e})/k}\Big(\frac{h}{P}\Big)^{(p_j-p_{j-e})/k},
\]
where $S_j=\binom{j+2}{3}$ and $n_j=\binom{j+2}{2}$. By Pascal's identity, $S_{s+1}-S_s=n_s$, thus
\[
 S_j-S_{j-e}=\sum_{s=j-e}^{j-1}n_s\ge e n_{j-e}=ek.
\]
On the other hand, since $p_j=\lfloor\frac{(j+1)^2}{4}\rfloor$ and $k=n_{j-e}$, we have
\[
 p_j-p_{j-e}=O_e(j), \quad  k\sim j^2
\]
for $j$ sufficiently large in terms of $e$. Recalling that $qP\le1$ and $h/P\lesssim N$, we conclude from \eqref{eq:coefficient-volume-ratio} that
\[
 W\lesssim_{j,e}
 \left(\frac{\mathcal V_j}{\mathcal V_{j-e}}\right)^{1/k}
 \lesssim_{j,e}K^{\frac{e}{2}}N^{O_e(1/j)}.
\]
Fix $j_0=j_0(D,\eta)>D$ so that we lose at most  $N^\eta$. For $j\ge j_0$ we may use $j_0$ throughout, since $M>ej\ge ej_0$.
\end{proof}

\subsection{Proof of auxiliary lemma}
Finally, we fulfill our promise. 
\begin{proof}[Proof of Lemma~\ref{lem:gram-determinant}]
Let $t_i$ denote the $i$-th column of $T$. The $\ell$-th column of $TT^{\mathsf T}$ is $\sum_{i=1}^n T_{\ell,i}t_i$, so by multilinearity of the determinant,
\[
 \det(TT^{\mathsf T})
 =\sum_{i_1,\ldots,i_m=1}^n
    \det(t_{i_1},\ldots,t_{i_m})\prod_{\ell=1}^m T_{\ell,i_\ell}.
\]
Terms with repeated indices vanish. For each $m$-element subset $I=\{j_1<\cdots<j_m\}\subset\{1,2,\ldots,n\}$, the tuples whose entries constitute $I$ are indexed by permutations $\sigma$ of $\{1,2,\ldots,m\}$, and each such tuple has column determinant $\operatorname{sgn}(\sigma)\det T_I$. The remaining sum
\[
 \sum_\sigma \operatorname{sgn}(\sigma)
 \prod_{\ell=1}^m T_{\ell,j_{\sigma(\ell)}}
\]
is precisely $\det T_I$. Thus each subset $I$ contributes $(\det T_I)^2$, and summing over all $I$ proves the formula.
\end{proof}

\section{Rational approximation to the tangent slope}
\label{sec:directions}

Fix a short group of span $h$ with initial slope $\sigma=F'(X_0)$, and let $\Phi$ be as in Section~\ref{sec:packing}.
We shall see that the coefficient bound \eqref{eq:quotient-coeff} and the integrality of the leading form of $\Phi$ prevent the sheared lattice (defined in Subsection \ref{shear lattice} below) from having two linearly independent vectors of very small norm. By Minkowski's Second Theorem, there must be one very short nonzero vector. We then use this vector to approximate $\sigma$ by a rational number with a small denominator.

The main result of this section is the following rational approximation of $\sigma$. 
\begin{lemma}[Rational direction]\label{lem:rational-direction}
Fix $0<\eta<\frac{\tau}{10}$, and choose the auxiliary degree $j$ as in Lemma~\ref{lem:coefficients}. Each short group of span $h$, curvature scale $\rho$, and starting slope $\sigma$ admits a reduced fraction $\frac{s}{r}$ such that
\begin{equation}\label{eq:direction-bounds}
 \Big|\sigma-\frac{s}{r}\Big|\lesssim_\eta N^\eta\frac{\rho h^2}{rN}\quad \text{with }1\le r\lesssim_\eta N^\eta\frac{h^2}{N\rho},
\end{equation}
and the implied constants are independent of the group, $N$, and $f$.
\end{lemma}

\subsection{The sheared lattice} \label{shear lattice}

Let $(r,s)\in\Z^2\setminus\{(0,0)\}$. The line defined by $X(t)=X_0+tr$, $Y(t)=Y_0+ts$ goes through $(X_0,Y_0)$ and has slope $\frac{s}{r}$. On this line, in the notation of Section \ref{sec:cover} we have
\[
 \begin{aligned}
 x(t)&=X(t)-X_0=tr,\\
 y(t)&=Y(t)-\bigl[Y_0+\sigma(X(t)-X_0)\bigr]
      =t(s-r\sigma).
 \end{aligned}
\]
After the shear \eqref{eq:shear}, we have
\[
 \begin{aligned}
 u(t)&=x(t)+\gamma y(t)=t\bigl[r+\gamma(s-r\sigma)\bigr],\\
 v(t)&=y(t)=t(s-r\sigma).
 \end{aligned}
\]
Thus $(u(t),v(t))=t(u,v)$, where
\begin{equation}\label{eq:linear-shear-directions}
 \begin{pmatrix}u\\v\end{pmatrix}
 =
 \mathcal L\begin{pmatrix}r\\s\end{pmatrix}
 =
 \begin{pmatrix}1-\gamma \sigma & \gamma \\-\sigma&1\end{pmatrix}
 \begin{pmatrix}r\\s\end{pmatrix}.
\end{equation}
As $(r,s)$ ranges over $\Z^2$, the vector $(u,v)$ ranges over the lattice $\Lambda=\mathcal L\Z^2$. Since $\det\mathcal L=1$, the covolume of $\Lambda$ is $\operatorname{area}(\R^2/\Lambda)=1$.

Let $h_e$ denote the homogeneous part of $\Phi$ of degree $e$. Then $h_e(r,s)$ is the coefficient of $t^e$ in $\Phi(X_0+tr,Y_0+ts)$. To estimate it, write $c_{\ell,\nu,m}$ for the coefficient of $z^\ell U^\nu V^m$ in the expansion of $\Phi$ in $\mathcal B_e$. Since $z=(tv-at^2u^2)/E$ on the line, we have
\begin{equation}\label{eq:direction-top-degree}
 h_e(r,s)=
 \sum_{\substack{2\ell+\nu+m=e\\ \nu\in\{0,1\}}}
 c_{\ell,\nu,m}
 \left(-\frac{au^2}{E}\right)^\ell
 \left(\frac{u}{h}\right)^\nu
 \left(\frac{v}{q}\right)^m.
\end{equation}
Indeed, a term can contribute to the coefficient of $t^e$ only if $2\ell+\nu+m=e$, in which case we must take the quadratic term $-\frac{au^2}{E}t^2$ from each factor $z$. On one hand, since $\Phi\in\Z[X,Y]$ has degree $e$, $h_e$ is a nonzero form with integer coefficients, which means $h_e(r,s)$ is a nonzero integer for some $(r,s)$. 

On the other hand, since all coefficients are bounded by \eqref{eq:quotient-coeff}, we can get an upper bound of $h_e(r,s)$. Recall that $aP^2=E$ and $\frac{P}{h}=\sqrt{\frac{E}{q}}\le1$. Thus $\frac{au^2}{E}=(\frac{u}{P})^2$ and $\frac{|u|}{h}\le \frac{|u|}{P}$. Since $|c_{\ell,\nu,m}|\le W$ and $e\le D$, it follows from \eqref{eq:direction-top-degree} that
\[
 |h_e(r,s)|\lesssim_D W\left(\frac{|u|}{P}+\frac{|v|}{q}\right)^e.
\]
By Lemma~\ref{lem:coefficients}, $W\lesssim N^\eta K^{\frac{e}{2}}=N^\eta(qP)^e$. Hence
\begin{equation}\label{eq:integer-leading-form}
 |h_e(r,s)|\lesssim N^\eta\|(u,v)\|_*^e,
\end{equation}
where the convex norm $\|{}\cdot{}\|_*$ on $\R^2$ is defined by
\[
 \|(u,v)\|_*:=q|u|+P|v|=qP\left(\frac{|u|}{P}+\frac{|v|}{q}\right).
\]
The unit ball $B_*$ of this norm is the diamond with vertices $(\pm1/q,0)$ and $(0,\pm1/P)$. In particular, $\operatorname{area}(B_*)=\frac{2}{qP}$. We will use the contrast of $|h_e|$ in two coordinates to force a conclusion.

\subsection{Finding a short lattice vector}

Let $\lambda_1$ be the smallest value of $\lambda$ for which the diamond $\lambda B_*$ contains a nonzero lattice vector in $\Lambda$, and $\lambda_2$ be the smallest value for which it contains two linearly independent lattice vectors in $\Lambda$. These are the successive minima of $B_*$ with respect to $\Lambda$. 
\begin{proposition} We have
\begin{equation}\label{eq:direction-minima}
 \lambda_2\gtrsim N^{-\frac{\eta}{e}},
 \qquad
 \lambda_1\lesssim qP\,N^{\frac{\eta}{e}}.
\end{equation}    
\end{proposition}

We use Minkowski's Second Theorem to prove it.
\begin{theorem}[Minkowski's second theorem
{\cite[Section~3.5]{T19}}]
\label{thm:planar-minkowski}
Let $\Lambda$ be a full-rank lattice in $\R^2$ and let $B_*$
be the unit ball of a norm on $\R^2$. If $\lambda_1,\lambda_2$
are the successive minima of $B_*$ with respect to $\Lambda$,
then
\[
 2\,\operatorname{area}(\R^2/\Lambda)
 \le \lambda_1\lambda_2\,\operatorname{area}(B_*)
 \le 4\,\operatorname{area}(\R^2/\Lambda).
\]
\end{theorem}
\begin{remark}
Here, both constants in the theorem are sharp. Geometrically speaking, when $B_*$ is the Euclidean unit ball, the theorem says that the two shortest independent lattice vectors in $\Lambda$ are almost orthogonal to each other, and this extends to higher dimensions as well. 
\end{remark}

\begin{proof}
We first choose two linearly independent vectors $w_1,w_2\in\Lambda$ with $\|w_i\|_*=\lambda_i$, $i=1,2$. The $e+1$ vectors $w_2+tw_1$, $t=0,1,\ldots,e$, have distinct directions and norm at most $(e+1)\lambda_2$ (see Figure~\ref{fig:successive-minima} for $e=3$). Set $d_i=\mathcal L^{-1}w_i\in\Z^2$. 

\begin{figure}[htbp]
\centering
\definecolor{mindir}{RGB}{44,75,163}
\definecolor{minrays}{RGB}{145,30,61}
\begin{tikzpicture}[
    x=.222mm,y=.102mm,line join=round,line cap=round,font=\small,
    lattice/.style={fill=black!50},
    onaxis/.style={fill=mindir},
    offaxis/.style={fill=minrays},
    ray/.style={draw=minrays,line width=.67pt},
    every node/.style={inner sep=1.4pt}]

  \coordinate (O) at (0,0);
  \draw[draw=black!78,fill=black!2,line width=.62pt]
    (256,0) -- (0,256) -- (-256,0) -- (0,-256) -- cycle;
  \draw[draw=mindir,fill=mindir!9,line width=.85pt]
    (78,0) -- (0,78) -- (-78,0) -- (0,-78) -- cycle;

  \foreach \j in {-1,0,1}{
    \draw[black!27,line width=.4pt] ({-252+16*\j},{60+240*\j}) -- ({252+16*\j},{-60+240*\j});
    \foreach \i in {-4,...,4}
      \fill[lattice] ({63*\i+16*\j},{-15*\i+240*\j}) circle[radius=1.38pt];
  }

  \draw[mindir,line width=.7pt] (-189,45) -- (189,-45);
  \foreach \i in {-3,-2,-1,1,2,3}
    \fill[onaxis] ({63*\i},{-15*\i}) circle[radius=1.73pt];
  \foreach \i in {-1,1}
    \draw[mindir,line width=.5pt] ({63*\i},{-15*\i}) circle[radius=2.55pt];

  \draw[minrays!60,line width=.5pt] (16,240) -- (205,195);
  \foreach \t/\lab in {0/w_2,1/w_2+w_1,2/w_2+2w_1,3/w_2+3w_1}{
    \coordinate (p) at ({16+63*\t},{240-15*\t});
    \draw[ray] (O) -- (p);
    \fill[offaxis] (p) circle[radius=1.85pt];
    \node[above=2.5pt,minrays,font=\footnotesize] at (p) {$\lab$};
  }
  \fill[black] (O) circle[radius=1.65pt];
  \node[below=2pt] at (O) {$0$};
  \node[below=4pt,mindir] at (63,-15) {$w_1$};
  \node[above=2pt,mindir] at (126,-30) {$2w_1$};
  \node[above=2pt,mindir] at (189,-45) {$3w_1$};
  \fill[black!80] (-16,-240) circle[radius=1.73pt];
  \node[below left=1.6pt,black!80] at (-16,-240) {$-w_2$};

  \draw[mindir,line width=.43pt] (-38,-40) -- (-68,-95);
  \node[below=0pt,mindir] at (-68,-95) {$\lambda=\lambda_1$};
  \draw[black!75,line width=.43pt] (-130,126) -- (-155,184);
  \node[above=0pt] at (-155,184) {$\lambda=\lambda_2$};
\end{tikzpicture}
\caption{The two successive minima of $\Lambda$. }
\label{fig:successive-minima}
\end{figure}
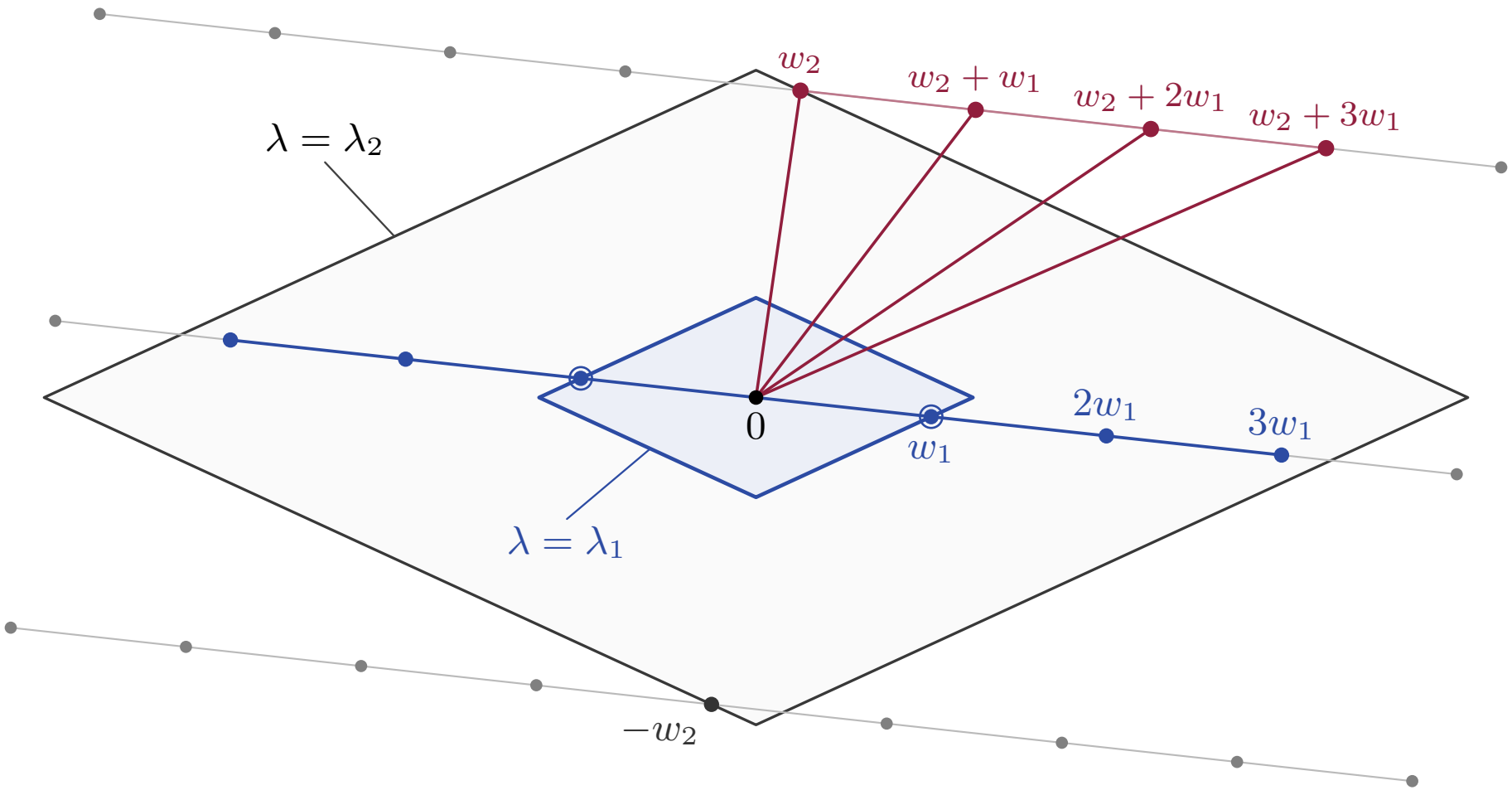

If $\lambda_2\ll N^{-\frac{\eta}{e}}$, then $|h_e(d_2+td_1)|<1$ by \eqref{eq:integer-leading-form} and thus $h_e(d_2+td_1)=0$ for all $t=0,1,\dots, e$ by integrality. Since $h_e$ is homogeneous and $d_1,d_2$ are linearly independent, $h_e(d_2+td_1)$ is a nonzero polynomial in $t$ of degree at most $e$. Thus, we arrive at a contradiction by the Fundamental Theorem of Algebra.  This proves the first inequality in \eqref{eq:direction-minima}. For the second we use Minkowski's Second Theorem. Since $\operatorname{area}(B_*)=\frac{2}{qP}$ and $\operatorname{area}(\R^2/\Lambda)=1$, we obtain
\[
 \lambda_1\lambda_2\le 2qP.
\]
Dividing by $\lambda_2\gtrsim N^{-\frac{\eta}{e}}$ gives the second inequality in \eqref{eq:direction-minima}.
\end{proof}

\subsection{Completion of the proof of Lemma~\ref{lem:rational-direction}}

\begin{proof}
Choose $(u,v)\in\Lambda$ with $\|(u,v)\|_*=\lambda_1$. By \eqref{eq:direction-minima}, $q|u|+P|v|\lesssim qP N^{\frac{\eta}{e}}$, therefore
\[
 |u|\lesssim P N^{\frac{\eta}{e}},
 \qquad
 |v|\lesssim q N^{\frac{\eta}{e}}.
\]
Let $(r,s)=\mathcal L^{-1}(u,v)\in\Z^2 \backslash\{(0,0)\}$. By \eqref{eq:linear-shear-directions} we have
\[
s-r\sigma=v, \quad r=u-\gamma v.
\]
To obtain \eqref{eq:direction-bounds}, we need to estimate $P,q, \gamma$.  Recall from \eqref{eq:cubic-taylor}, \eqref{eq:tube-scales} and the definitions of $P$ and $q$ that
\[
 P\sim\frac{h^2}{\rho N},\qquad q\sim\frac{\rho h^2}{N}.
\]
Also \eqref{eq:shear} gives \[|\gamma|=\frac{|b|}{2a^2}\lesssim\rho^{-2},\] since $|b|\lesssim N^{-2}$ and $a\sim\frac{\rho}{N}$. Thus 
\[
|r\sigma-s|\lesssim_\eta N^\eta\frac{\rho h^2}{N},\quad |r|\lesssim_\eta N^\eta\frac{h^2}{N\rho}.
\]

Since $\frac{h^2}{N}\le N^{-2\tau}$ and $\rho\le1$, we have $|v|\lesssim N^{-2\tau+\eta/e}<1$ for large $N$. If $r=0$, then $s=v=0$, so $(r,s)$ is the origin, a contradiction. Thus $r\ne0$. Changing the sign of $(r,s)$ if necessary and dividing by $\gcd(r,s)$ gives \eqref{eq:direction-bounds}. 

\end{proof}

Note that the inequality $|r\sigma-s|\le A$ places the starting slope $\sigma$ in the interval
\[
 \left[\frac sr-\frac Ar,\frac sr+\frac Ar\right].
\]
In Section~\ref{sec:counting} we shall compare the length $2A/r$ of this interval with the gap between successive starting slopes to bound the number of groups giving rise to the same fraction $s/r$.

\section{Counting the short groups}
\label{sec:counting}

We now complete the proof of Theorem~\ref{thm:main}. To each short group we assign a reduced fraction $\frac{s}{r}$ as in Lemma~\ref{lem:rational-direction}. It therefore suffices to bound the number of groups assigned to any one fraction and the number of distinct fractions that can  occur.

\subsection{Short groups associated to a single rational}

Fix a dyadic $\rho$ as in Section~\ref{sec:short-groups}. We first count the short groups in this curvature range with span $ h\sim H_0$, where $H_0\le H$ is dyadic. To each group we assign a reduced fraction $\frac{s}{r}$ given by Lemma~\ref{lem:rational-direction}. Define 
\begin{equation}\label{eq:common-direction-bounds}
R=C_\eta N^\eta\frac{H_0^2}{N\rho},\quad
A=C_\eta N^\eta\frac{\rho H_0^2}{N}
\end{equation}
with a suitable constant $C_\eta$. By \eqref{eq:direction-bounds} we have 
\[
\Big|\sigma-\frac{s}{r}\Big|\le \frac{A}{r}, \quad r\le R. 
\]
Notice that 
\begin{equation}\label{eq:product-direction-bounds}
 AR\sim_\eta N^{2\eta}\frac{H_0^4}{N^2}
 \lesssim N^{2\eta-4\tau},
\end{equation}
which tends to zero with $N$ since $\eta<\tau$. This ensures that 
\[
\frac{A}{r}\ll \frac{1}{r^2}
\]
for $r\le R$. In other words, the interval length is smaller than the minimum spacing between distinct rational numbers with denominators $\sim  r$, thus the intervals centered at different fractions do not overlap. 

There is also a balance between $A$ and $R$ since $\rho$ does not occur in \eqref{eq:product-direction-bounds}. For a fixed $H_0$, larger curvature $\rho$ yields a smaller denominator bound $R$, hence fewer fractions $\frac{s}{r}$. In the extreme case, if $\rho\sim 1$, then $R<1$ by $\eta<\tau$, and no fractions exist. On the other hand, smaller $\rho$ allows for larger denominators, but then the length $\frac{A}{r}$ of the interval gets smaller, thus the approximation is better. 

Now let $X_0<X_0'$ be the initial horizontal coordinates of two of our groups, and write $\sigma=F'(X_0)$ and $\sigma'=F'(X_0')$. If $h_1$ is the span of the first group, then $X_0+h_1\le X_0'$. Since $F''\ge0$, it follows that
\begin{equation}\label{eq:group-slope-gap}
 \sigma'-\sigma
 = \int_{X_0}^{X_0'}F''(X)\,dX
 \ge \int_{X_0}^{X_0+h_1}F''(X)\,dX
 \ge g,
\end{equation}
where $g\sim \frac{\rho H_0}{N}$ is a parameter now. For the last inequality we used $h_1\ge H_0$ and $F''\sim \frac{\rho}{N}$.

Let $R_0$ be dyadic, $1\le R_0\le R$, and suppose that $r\sim R_0$. We assume $R\ge 1$ here since there would be no fractions if $R<1$. As shown above, a given fraction $\frac{s}{r}$ restricts $\sigma$ to an interval of length $\frac{2A}{r}$. It follows from \eqref{eq:group-slope-gap} that at most $1+\frac{2A}{R_0g}$ groups give rise to the same $\frac{s}{r}$. Then it suffices to count the number of fractions $\frac{s}{r}$.

\subsection{Counting fractions on short intervals}

 Using only $|\sigma|\le1$ we would have $O(R_0^2)$ choices of $\frac{s}{r}$, giving $O(R_0^2+AR_0/g)$ groups. For $\rho\sim N^{-\frac{1}{2}}$, $H_0\sim N^{\frac{1}{2}-\tau}$ and $R_0=R$, we have
\[
 R^2\sim N^{1-4\tau+2\eta},
 \qquad
 \frac{AR}{g}\sim N^{1-3\tau+2\eta}.
\]
Both of them are almost $N$, so the above rough estimate gives too large an upper bound.

To count the fractions more accurately, we use the curvature bound at the start of each group. Write $Nt_i$ for the initial horizontal coordinate of the $i$-th short group. Then $t_i\in[0,1]$, the starting slope is $f'(t_i)$ and $f''(t_i)<2\rho$. Two distinct reduced fractions in the given range satisfy
\begin{equation}\label{eq:reduced-fraction-spacing}
 \left|\frac sr-\frac{s'}{r'}\right|
 =\frac{|sr'-s'r|}{rr'}
 \ge \frac1{4R_0^2}.
\end{equation}
To better illustrate the idea, suppose for a moment that $f''\sim\rho$ throughout $[0,1]$. Then
\[
 f'(1)-f'(0)=\int_0^1 f''(t)\,dt\sim\rho,
\]
and all the fractions $\frac{s}{r}$ would lie in an interval of length $O(\rho+\frac{A}{R_0})$. By \eqref{eq:reduced-fraction-spacing}, the number of fractions is bounded by $O(1+\rho R_0^2+AR_0)=O(1+\rho R_0^2)$ in view of \eqref{eq:product-direction-bounds}, which is much better compared with $O(R_0^2)$ when $\rho$ is small. 

In general, we apply the same argument on an interval $J\subset[0,1]$ of length $\ell$ containing one of the $t_i$. Since $\|f'''\|_\infty\le1$,
\[
 0\le f''(t)\le f''(t_i)+|t-t_i|\le 2\rho+\ell
 \qquad(t\in J).
\]
It follows that $|f'(J)|\le 2\rho\ell+\ell^2$. The fractions corresponding to $t_i\in J$ lie within $\frac{A}{R_0}$ of $f'(J)$, so by \eqref{eq:reduced-fraction-spacing} there are $O(1+\rho\ell R_0^2+\ell^2R_0^2+AR_0)$ such fractions if we fix such a $J$. 

Now $AR_0\le AR\lesssim1$, and taking $\ell=R_0^{-1}$ makes $\ell^2R_0^2=1$ as well. Thus if we partition $[0,1]$ into $R_0$ intervals of length $R_0^{-1}$, we have $O(1+\rho R_0)$ choices of $\frac{s}{r}$ for each $J$, giving a total of
\begin{equation}\label{eq:localized-rational-count}
 O(R_0+\rho R_0^2)
\end{equation}
possible pairs $(J,\frac{s}{r})$. In fact $\rho R_0\le\rho R\lesssim N^{\eta-2\tau}\ll1$, so each $J$ contributes only $O(1)$ fractions.

\subsection{The group count}

For fixed $\rho$, $H_0$ and $R_0$, there are $O(R_0)$ possible fractions $\frac{s}{r}$, each accounting for at most $1+\frac{2A}{R_0 g}$ groups. Hence
\begin{align}
 \#\{\text{groups in these ranges}\}
 &\lesssim R_0\left(1+\frac{A}{R_0g}\right)\notag\\
 &\lesssim R+\frac Ag\notag\\
 &\lesssim N^\eta\left(\frac{H_0^2}{N\rho}+H_0\right)
 \lesssim N^\eta H,
 \label{eq:four-counting-costs}
\end{align}
where in the last inequality we used $H_0\le H$ and $\rho\gtrsim N^{-\frac{1}{2}}$.

Since $H,R\lesssim N^{\frac{1}{2}+\eta}$ and $N^{-\frac{1}{2}}\lesssim \rho\le 1$, there are $O(\log N)$ choices for each of $\rho, H_0$ and $R_0$. Also there are $L_0\lesssim_{\tau,\eta} 1$ points in each short group, therefore
\begin{equation}\label{eq:short-count}
 \#\{\text{points in short groups}\}
 \lesssim_{\tau,\eta} N^\eta H(\log N)^3
 =o(\sqrt N),
\end{equation}
where we used $\eta<\tau$ again.

Combining \eqref{eq:short-count} with the estimates for points of small curvature, long groups and incomplete groups in Section~\ref{sec:short-groups}, we obtain
\begin{equation}\label{eq:total}
 S_N(f)\lesssim N^{\frac{1}{2}}+\Big(1+\frac{N}{H}\Big)\log N
 \lesssim_\varepsilon N^{\frac{1}{2}+\varepsilon},
\end{equation}
since $H=N^{\frac{1}{2}-\tau}$ and $\tau<\frac{\varepsilon}{10}$. This proves Theorem~\ref{thm:main} for $B=1$. The general case follows by the rescaling argument in Section~\ref{sec:statement}.

\section{Proof of Theorem~\ref{thm:bv}: the bounded variation case}
\label{sec:bv}

The only usage of the Lipschitz condition on $f'''$ was to estimate the remainder in \eqref{eq:cubic-taylor}. For our purposes it will be enough to replace $x^4$ by $Hx^3$ in this estimate. Under the bounded variation hypothesis, this weaker estimate holds after discarding at most $N/H$ short groups in each curvature range.

As in Section~\ref{sec:statement}, we may assume $B=1$. The bounds \eqref{eq:physical} still hold, and
\begin{equation}\label{eq:bv-scaled}
 \Var_{J^*}(F''')=N^{-2}\Var_{J^*/N}(f'''),\qquad \Var_{[0,1]}(f''')\le1
\end{equation}
for every interval $J^*\subset[0,N]$. Points with small curvature are handled as before in Section~\ref{sec:short-groups}. For points with large curvature, we still define groups with $L_0$ points. Long groups and the possible incomplete group are handled in exactly the same way as before. The choices of parameters such as $\kappa, H$ stay the same. 

Now we describe the modifications. In each curvature range of Section~\ref{sec:short-groups}, we discard the short groups for which $\Var_{J^*}(F''')>\frac{H}{N^3}$, where $J^*=[X_0,X_0+h]$. Since the intervals $J^*$ are disjoint within each curvature range, we have
\[
 \sum_{J^*}\Var_{J^*}(F''')\le\Var_{[0,N]}(F''')\le N^{-2}.
\]
Thus we have discarded at most $\frac{N}{H}$ groups, at a cost of at most $\frac{L_0N}{H}$ points per curvature range, as for the long groups.

On each of the remaining groups, the remainder in \eqref{eq:cubic-taylor} satisfies
\[
\begin{aligned}
 |y-ax^2-bx^3|
 &=\left|\frac12\int_0^x(x-t)^2\bigl(F'''(X_0+t)-F'''(X_0)\bigr)\,dt\right|\\
 &\le\frac{x^3}{6}\Var_{J^*}(F''')\le\frac{Hx^3}{6N^3}.
\end{aligned}
\]
The last two terms in \eqref{eq:shear-identity} are still $O(x^4/(\rho N^3))$ by \eqref{eq:physical} and \eqref{eq:curvature-comparable}. Since $x\le h\le H$ and $\rho\le1$, we obtain $|v-au^2|\le E_{\mathrm{BV}}$, where
\begin{equation}\label{eq:bv-error}
 E_{\mathrm{BV}}=C\frac{Hh^3}{\rho N^3}.
\end{equation}
With $P=\sqrt{E_{\mathrm{BV}}/a}$ and $q=ah^2$, we have
\[
 N^{-1}\lesssim\frac Ph\sim\frac{\sqrt{Hh}}{\rho N}\lesssim N^{-\tau},
 \qquad
 qP\sim\frac{h^3\sqrt{Hh}}{N^2}\le\frac{H^4}{N^2}=N^{-4\tau}.
\]
These are the same bounds on $\frac{P}{h}$ and $qP$ as before, so the arguments of Sections~\ref{sec:cover} and~\ref{sec:packing} apply without change.

To obtain the rational approximation, we observe that
\[
 |\gamma|q\lesssim\frac{h^2}{\rho N}\lesssim P
 \sim\frac{h\sqrt{Hh}}{\rho N}\le\frac{Hh}{\rho N}.
\]
The proof of Lemma~\ref{lem:rational-direction} therefore gives \eqref{eq:direction-bounds} with $h^2$ replaced by $Hh$ in the bound on $r$ only.

Accordingly, in \eqref{eq:common-direction-bounds} we take
\[
 R=C_\eta N^\eta\frac{HH_0}{N\rho},\qquad
 A=C_\eta N^\eta\frac{\rho H_0^2}{N}.
\]
Since $H_0\le H$, we still have $\rho R\lesssim N^{\eta-2\tau}$ and $AR\lesssim N^{2\eta-4\tau}$. For fixed $\rho$, $H_0$ and $R_0$, the number of groups is therefore bounded as in \eqref{eq:four-counting-costs} by a constant multiple of
\[
 R+\frac Ag\lesssim N^\eta H_0\left(\frac{H}{N\rho}+1\right)
 \lesssim N^\eta H_0,
\]
where we used $\rho\gtrsim N^{-\frac{1}{2}}$. Summing as in Section~\ref{sec:counting} proves Theorem~\ref{thm:bv}.

\section{A smooth example exceeding the square-root bound}\label{sec:endpoint}

In the appendix of~\cite{BP89}, Bombieri and Pila construct a smooth convex curve containing $\gtrsim\sqrt{N\log N}$ lattice points in a square of side $N$. Their construction depends on $N$. Here we keep the curve fixed and vary only the dilation. 

\begin{proposition}\label{prop:endpoint}
There exists a fixed strictly convex function $f\in C^\infty([0,1])$ with $f''>0$ on $[0,1)$ and $\max_{0\le r\le4}\|f^{(r)}\|_\infty\le1$ such that
\begin{equation}\label{eq:endpoint}
 S_N(f)\gtrsim\frac{\sqrt{N\log N}}{\log\log N}
\end{equation}
for infinitely many perfect squares $N$.
\end{proposition}

The idea of the proof is the following. Suppose we divide $[0,1]$ into $m$ equal intervals and take a parabolic arc over each of them. If, after a common dilation by $N$, each arc contributes $\gtrsim\sqrt{N/m}$ lattice points, we obtain $\gtrsim\sqrt{mN}$ points in all. To keep the curve fixed while allowing $m$ to grow, we shall take infinitely many parabolic arcs of decreasing lengths and choose the dilation to suit the first $m$ of them. We shall also have to make the joins smooth without losing too many lattice points.

The notation introduced below is local to this section.
\subsection{Small parabolic arcs}

We first choose the lengths of the arcs. We shall use the first $m$ arcs for a dilation $N=L^2$ with $\log L\sim m$. Thus in \eqref{eq:endpoint}, we can afford to lose a factor of $\log m$ in the count $L\sqrt m$ for $m$ equal intervals.

We look at a portion of the parabola $(s^2,-as)$, where $u\le s\le2u$ and $a,u>0$. Writing $t=s-u$, its displacement from the left endpoint is
\[
 \Gamma_{u,a}(t)=\bigl(t(2u+t),-at\bigr),\qquad 0\le t\le u.
\]
If $Lu,La\in\Z$, then $L^2\Gamma_{u,a}(\ell/L)\in\Z^2$ for $\ell=0,\ldots,Lu$. Thus starting from a lattice point we get $Lu+1$ lattice points, including both ends. The horizontal length of the original arc is only $3u^2$. Notice that we can make the arc as flat as we want, which makes $a$ small, without affecting the count, provided that we clear the denominator of $a$.

For the $i$-th arc, we write $u=u_i$. We want $\sum_i3u_i^2=1$ and $\sum_{i\le m}u_i\gtrsim\frac{\sqrt{m}}{\log m}$. Taking $u_i$ of order $i^{-\frac{1}{2}}$ would give the full gain of $\sqrt m$, but the lengths would have divergent sum. Instead, we take a dyadic version of $\big(\sqrt i\log(2i)\big)^{-1}$.

To build such a sequence $\{u_i\}$, we partition $[0,1)$ from left to right in three steps. First, we divide $[0,1)$ into intervals $I_k$ ($k=1,2,\ldots$) of length $2^{-k}$, so that $\sum_{k\ge1}|I_k|=1$. Next, we further divide each $I_k$ equally into $2^k$ subintervals $J_j$, indexed by the levels $2\le 2^k\le j<2^{k+1}$; each $J_j$ has length $4^{-k}\sim j^{-2}$. Finally, we divide each level-$j$ interval $J_j$ equally into $3\cdot4^{j-k}\sim 4^j/j^2$ subintervals, each of length $4^{-k}/(3\cdot4^{j-k})=3u^2$, where $u=(3\cdot2^j)^{-1}$. Here the index $i$ counts all these small subintervals from left to right, so $u_i=(3\cdot2^j)^{-1}$ when the $i$-th subinterval belongs to level $j$. Listing these values gives a nonincreasing sequence $\{u_i\}_{i\ge1}$ satisfying
\[
 \sum_{i\ge1}3u_i^2=\sum_{k\ge1}2^{-k}=1,\qquad u_i^{-1}\lesssim\sqrt i\log(2i).
\]
Indeed, by the time we reach level $j>2$, we already have $\gtrsim4^j/j^2$ arcs from level $j-1$, which gives $i\gtrsim4^j/j^2$, hence $j\lesssim\log(2i)$ and $u_i^{-1}=3\cdot2^j\lesssim j\sqrt i\lesssim \sqrt{i}\log(2i)$.

Starting at the origin and putting the arcs end to end gives the entire curve. We still have to choose $a=a_i$ on each arc. At the $i$-th join we want
\[
 -\frac{a_i}{4u_i}<-\frac{a_{i+1}}{2u_{i+1}}
\]
so that the slope increases. Since $u_{i+1}/u_i$ is either $1$ or $1/2$, any fixed ratio $a_{i+1}/a_i<1/4$ will do. We take $a_i=16^{-i}$ to keep the denominators powers of two.

\subsection{Smoothing the joins}

We reserve the middle half $u_i/4\le t\le3u_i/4$ of each parameter interval for the count. The difficulty in rounding off the corners is to control the derivatives as the joins accumulate at $1$. Up to rescaling, however, there are only two corners to smooth.

We move the $i$-th join to the origin and take $u_i^2$ and $a_i u_i$ as units on the two axes. The arcs to the left and right now lie on
\[
 P(\xi)=2-\sqrt{4+\xi},\qquad Q(\xi)=\frac{\theta-\sqrt{\theta^2+\xi}}{16},
\]
respectively, where $\theta=u_{i+1}/u_i\in\{1,\frac{1}{2}\}$. In either case, the graph near $0$ is given by $\max(P,Q)$.

Choose a smooth convex function $\chi$ with $\chi(t)=|t|$ for $|t|\ge\varepsilon$, for instance by convolving $|t|$ with a nonnegative, even $C^\infty$ bump function of integral $1$ supported in $[-\varepsilon,\varepsilon]$. In the identity
\[
 \max(P,Q)=\tfrac12(P+Q+|P-Q|), 
\]
we replace $|P-Q|$ by $\chi(P-Q)$. Since the two graphs cross transversely, we can confine the change to an arbitrarily small neighborhood of $0$ in both cases by taking $\varepsilon$ small enough. In particular, in the original coordinates the smoothing intervals around distinct joins are disjoint and stay outside the reserved middle halves $u_i/4\le t\le 3u_i/4$. The second derivative is at least $\min(P'',Q'')>0$, since $\chi''\ge0$ and $|\chi'|\le1$.

We call the resulting function $g$. Undoing the change of units gives $|g^{(r)}|\lesssim_r a_i u_i^{1-2r}$ for $r\ge1$, the same bound as on the rest of the $i$-th arc. Since $u_i^{-1}\lesssim\sqrt i\log(2i)$ whereas $a_i=16^{-i}$, we may extend $g$ smoothly to $1$ with all derivatives of positive order zero there.

\subsection{Counting the lattice points}

We first choose a fixed positive integer $d$ so that $f=g/d$ satisfies $\max_{0\le r\le4}\|f^{(r)}\|_\infty\le1$. To find a single dilation for the first $m$ arcs, we need a multiple of $d\,16^m$ to clear the denominators of $a_i/d$. An extra factor of $3$ suffices for the $u_i$, since the level of $u_i$ is at most $i+1$. Thus with $L=3d\,16^m$ we have $Lu_i\in4\Z$ and $La_i/d\in\Z$ for $i\le m$.

Before smoothing, the first arc starts at the origin and each successive arc takes us from one lattice point to another after dilation, by our observation about $\Gamma_{u_i,\frac{a_i}{d}}$. We count only the $\frac{Lu_i}{2}+1$ integers $\frac{Lu_i}{4}\le\ell\le\frac{3Lu_i}{4}$, for which the graph was left untouched. Hence
\[
 S_{L^2}(f)\ge\frac L2\sum_{i\le m}u_i\ge\frac L2 m u_m\gtrsim\frac{L\sqrt m}{\log m},
\]
which proves \eqref{eq:endpoint} with $N=L^2$, since $m\sim\log N$.

\section{The \texorpdfstring{$C^3$}{C3} case}\label{sec:c3-comparison}

Using the ordinary quadratic Taylor approximation on shorter arcs without the shear, we obtain the following partial result towards Conjecture~\ref{conj:c3-square-root}. The subscripts $3$ in this section simply remind us that we are working under the $C^3$ assumption. 

\begin{theorem}\label{thm:c3}
Let $B\ge1$ and let $f\in C^3([0,1])$ be strictly convex with $\max_{0\le r\le3}\|f^{(r)}\|_\infty\le B$. Then for every $\varepsilon>0$ and every real $N\ge2$,
\[
 S_N(f)\lesssim_{B,\varepsilon}N^{\frac{4}{7}+\varepsilon}.
\]
\end{theorem}

\begin{proof}
As in Section~\ref{sec:statement}, we may take $B=1$ and $N$ large. Also, we fix $0<\tau<\min(\frac{\varepsilon}{10},\frac{1}{20})$ and $0<\eta<\frac{\tau}{10}$. We divide the points into groups as in Section~\ref{sec:short-groups}, with $L_0$ to be chosen below. The curvature cutoff is still $\kappa=N^{-\frac{1}{2}}$, whereas for the span we replace $H$ by
\[
 H_3=N^{\frac{3}{7}-\tau}.
\]
There are $O(\sqrt N)$ points of small curvature and $O\big((1+N/H_3)\log N\big)$ points in long or incomplete groups. It remains to count the points in short groups.

Fix a short group of span $h$ in the curvature range $\rho$. As usual, let $\sigma=F'(X_0)$ and $a=F''(X_0)/2\sim\frac{\rho}{N}$. We omit the horizontal shear and directly take $u=X-X_0$ and $v=Y-F(X_0)-\sigma u$. By recalling $|F'''|\le N^{-2}$, we see from Taylor's formula that $|v-au^2|\le E_3:=\frac{h^3}{6N^2}$ on the arc. Set $q=ah^2$ and $P=\sqrt{E_3/a}$. We have
\[
 (qP)^2=ah^4E_3\sim\frac{\rho h^7}{N^3}\lesssim N^{-7\tau},
 \quad N^{-1/2}\lesssim\frac Ph\sim\sqrt{\frac h{\rho N}}\lesssim N^{-\frac{1}{28}},
\]
where we have used $1\le h\le H_3$ and $\tfrac12 N^{-\frac{1}{2}}<\rho\le1$.

In particular, $\delta=(\frac{P}{h})^2\le1$ and hence all the adapted monomials of a given degree are bounded on the arc. We also have
\[
 \mathcal V_D=(qP)^{S_D}\Big( \frac{h}{P} \Big)^{p_D}\lesssim_D N^{\frac{p_D-7\tau S_D}{2}}.
\]
We choose $D$ large enough that $7\tau S_D>p_D$ and then take $j$ and $L_0$ as in Section~\ref{sec:parameters}. We may now use $E_3$ in place of $E$ in the arguments of Sections~\ref{sec:cover} and~\ref{sec:packing} to obtain a primitive absolutely irreducible factor $\Phi$ of degree $2\le e\le D$ for which $W\lesssim N^\eta(qP)^e$.

Consider next the lattice argument in Section~\ref{sec:directions}. Its elements are now simply $(r,s-r\sigma)$, where $(r,s)\in\Z^2$. As before, there is a nonzero vector in this lattice satisfying $|r|\lesssim N^\eta P$ and $|s-r\sigma|\lesssim N^\eta q$. Also note that $N^\eta q\lesssim N^\eta \frac{H_3^2}{N}\ll 1$, so that $r\ne0$. If $h\sim H_0$, with $H_0$ dyadic, we thus have a reduced fraction $\frac{s}{r}$ with
\[
 1\le r\le R:=C_\eta N^\eta\frac{H_0^{3/2}}{\sqrt{\rho N}},
 \quad |s-r\sigma|\le A:=C_\eta N^\eta\frac{\rho H_0^2}{N}.
\]

Notice that $AR\lesssim N^{2\eta-7\tau/2}\ll1$ as before. We have to be a little more careful in counting the fractions, since $\rho R$ may now be large. Fix a dyadic $R_0$ with $1\le R_0\le R$ and consider the fractions with $r\sim R_0$. As in Section~\ref{sec:counting}, we partition $[0,1]$ into $R_0$ intervals of length $R_0^{-1}$. If one of these intervals $J\subset [0,1]$ contains a starting point $X_0/N$, then $f''\le2\rho+R_0^{-1}$ throughout $J$ since $|f'''|\le1$. Hence $|f'(J)|\le2\rho R_0^{-1}+R_0^{-2}$. The fractions assigned to groups starting in $J$ lie within $\frac{A}{R_0}$ of $f'(J)$. Since distinct fractions are at least $\frac{1}{4R_0^2}$ apart, we have $O(1+\rho R_0+AR_0)=O(1+\rho R_0)$ choices of reduced fractions on each interval.

We also recall that the starting slopes are separated by at least $g\sim \frac{\rho H_0}{N}$, and thus at most $1+\frac{2A}{R_0g}$ groups give rise to any given fraction. For fixed $\rho,H_0,R_0$ we conclude that
\[
 \#\{\text{short groups}\}\lesssim R_0(1+\rho R_0)\left(1+\frac{A}{R_0g}\right)
 \le (1+\rho R)\left(R+\frac Ag\right).
\]
Since $H_0\le H_3\lesssim\rho N$, we have
\[
 R+\frac Ag\lesssim N^\eta H_0,\quad
 \rho R\lesssim N^\eta\sqrt{\frac{\rho H_0^3}{N}}\le N^{\frac{1}{7}+\eta}.
\]
This gives $O(N^{\frac{4}{7}-\tau+2\eta})$ groups in each case. As $2\eta<\tau$ and $L_0$ is fixed, summing over the $O\big((\log N)^3\big)$ choices of $\rho,H_0,R_0$ gives $O(N^{\frac{4}{7}})$ points in short groups. The result follows since $\frac{N}{H_3}=N^{\frac{4}{7}+\tau}$ and $\tau<\varepsilon$.
\end{proof}

\bibliographystyle{alpha}
\bibliography{references}

@article{DG24,
  author = {Demeter, C. and Germain, P.},
  title = {{$L^2$} to {$L^p$} bounds for spectral projectors on the {Euclidean} two-dimensional torus},
  journal = {Proc. Edinb. Math. Soc. (2)},
  volume = {67},
  number = {2},
  pages = {431--459},
  year = {2024},
  doi = {10.1017/S0013091524000099}
}

@article{Sogge88,
  author = {Sogge, Christopher D.},
  title = {Concerning the {$L^p$} norm of spectral clusters for second-order elliptic operators on compact manifolds},
  journal = {J. Funct. Anal.},
  volume = {77},
  number = {1},
  pages = {123--138},
  year = {1988},
  doi = {10.1016/0022-1236(88)90081-X}
}

@misc{Roy25,
  author = {Roy, Hrit},
  title = {Uniform decoupling for convex curves},
  year = {2025},
  howpublished = {arXiv:2505.02981}
}

@article{BL25,
  author  = {Bloom, T. F. and Lichtman, J. D.},
  title   = {The {Bombieri--Pila} determinant method},
  journal = {Essential Number Theory},
  volume  = {4},
  number  = {2},
  year    = {2025},
  pages   = {327--348}
}

@article{BP89,
  author  = {Bombieri, E. and Pila, J.},
  title   = {The number of integral points on arcs and ovals},
  journal = {Duke Math. J.},
  volume  = {59},
  number  = {2},
  year    = {1989},
  pages   = {337--357}
}

@misc{CZ25,
  author       = {Cairo, H. and Zhang, R.},
  title        = {Power loss for the {Mizohata--Takeuchi} conjecture on {$C^k$} convex hypersurfaces},
  howpublished = {arXiv:2512.08064},
  year         = {2025}
}

@article{CSS09,
  author  = {Caracciolo, S. and Sokal, A. D. and Sportiello, A.},
  title   = {Noncommutative determinants, {Cauchy--Binet} formulae, and {Capelli}-type identities. {I}. {Generalizations} of the {Capelli} and {Turnbull} identities},
  journal = {Electron. J. Combin.},
  volume  = {16},
  number  = {1},
  year    = {2009},
  note    = {Research Paper 103}
}

@article{CSS13,
  author  = {Caracciolo, S. and Sokal, A. D. and Sportiello, A.},
  title   = {Algebraic/combinatorial proofs of {Cayley}-type identities for derivatives of determinants and pfaffians},
  journal = {Adv. Appl. Math.},
  volume  = {50},
  number  = {4},
  year    = {2013},
  pages   = {474--594}
}

@misc{G12,
  author       = {Guth, L.},
  title        = {The polynomial method, Lecture 13: {Bézout} theorem},
  howpublished = {MIT OpenCourseWare, 18.S997},
  year         = {2012},
  url          = {https://ocw.mit.edu/courses/18-s997-the-polynomial-method-fall-2012/a08042f5391240a1018fcc1c9e55dc15_MIT18_S997F12_lec13.pdf}
}

@article{J26,
  author  = {Jarn{\'i}k, V.},
  title   = {{\"U}ber die {Gitterpunkte} auf konvexen {Kurven}},
  journal = {Math. Z.},
  volume  = {24},
  year    = {1926},
  pages   = {500--518}
}

@article{K13,
  author  = {Konstantopoulos, T.},
  title   = {A multilinear algebra proof of the {Cauchy--Binet} formula and a multilinear version of {Parseval}'s identity},
  journal = {Linear Algebra Appl.},
  volume  = {439},
  number  = {9},
  year    = {2013},
  pages   = {2651--2658}
}

@misc{OAI26,
  author       = {{OpenAI}},
  title        = {{Vojta}'s conjecture and strong {Bombieri--Lang}},
  howpublished = {OpenAI Math Release preprint},
  year         = {2026},
  month = {Dec.},
  url          = {https://github.com/openai/math/blob/main/preprints/Vojtas-conjecture-and-strong-Bombieri-Lang-December-11-2026/paper.pdf}
}

@article{P91,
  author  = {Pila, J.},
  title   = {Geometric postulation of a smooth function and the number of rational points},
  journal = {Duke Math. J.},
  volume  = {63},
  number  = {2},
  year    = {1991},
  pages   = {449--463}
}

@misc{PR24,
  author       = {Pratt, E. and Ranestad, K.},
  title        = {{Chow--Lam} recovery},
  howpublished = {arXiv:2412.02691},
  year         = {2024}
}

@article{S85,
  author  = {Schmidt, W. M.},
  title   = {Integer points on curves and surfaces},
  journal = {Monatsh. Math.},
  volume  = {99},
  number  = {1},
  year    = {1985},
  pages   = {45--72}
}

@article{SD74,
  author  = {Swinnerton-Dyer, H. P. F.},
  title   = {The number of lattice points on a convex curve},
  journal = {J. Number Theory},
  volume  = {6},
  number  = {2},
  year    = {1974},
  pages   = {128--135}
}

@book{T19,
  author    = {Tointon, M. C. H.},
  title     = {Introduction to Approximate Groups},
  publisher = {Cambridge University Press},
  year      = {2020},
  doi       = {10.1017/9781108652865}
}

\end{document}